\documentclass[journal]{new-aiaa} 
\usepackage[utf8]{inputenc}
\usepackage{booktabs}
\usepackage{graphicx}
\usepackage{amsmath}
\usepackage{longtable,tabularx}
\usepackage{empheq}
\usepackage{tikz}
\usepackage{bm}
\usepackage{float}
\usepackage{mathrsfs}

\renewcommand{\vec}{\mathbf}

\usepackage{subcaption}

\newtheorem{theorem}{Theorem}

\newenvironment{proof}{\paragraph{\textit{Proof}:}}{\hfill$\square$}
\usepackage{algorithmic}
\usepackage{listings}
\usepackage[linesnumbered,ruled,vlined]{algorithm2e}

\allowdisplaybreaks

\usepackage{setspace}
\title{Trajectory-Control Optimization and Hybrid Reduced-Order Modeling for Hypersonic Glide Vehicles}

\author{Diganta Bhattacharjee\footnote{Postdoctoral Research Associate, Department of Aerospace Engineering and Mechanics, Member AIAA; Email: dbhattac@umn.edu}, 
Darryl Williams\footnote{Graduate Student, Department of Aerospace Engineering and Mechanics; Email: will7322@umn.edu},
Graham V. Candler\footnote{McKnight Presidential Endowed Professor, Department of Aerospace Engineering and Mechanics, Fellow AIAA; Email: candler@umn.edu}, and
Maziar S. Hemati\footnote{Professor, Department of Aerospace Engineering and Mechanics, Associate Fellow AIAA; Email: mhemati@umn.edu}}
\affil{University of Minnesota, Minneapolis, MN 55455, USA}

\author{Matthias Heinkenschloss\footnote{Noah Harding Chair and Professor, Department of Computational Applied Mathematics \& Operations Research; Email: heinken@rice.edu}}
\affil{Rice University, Houston, TX 77005, USA}

\author{Jonathan R Cangelosi\footnote{Postdoctoral Scholar, Department of Aeronautics and Astronautics; Email: jcange@stanford.edu},
Radek Tezaur\footnote{Senior Research Engineer, Department of Aeronautics and Astronautics; Email: rtezaur@stanford.edu},
and
Charbel Farhat\footnote{Vivian Church Hoff Professor, Department of Aeronautics and Astronautics, and Institute for Computational and Mathematical Engineering, Fellow AIAA; Email: cfarhat@stanford.edu}}
\affil{Stanford University, Stanford, CA 94305, USA}

\begin{document}

\maketitle

\begin{abstract}
	This paper presents a multidisciplinary design analysis and optimization framework for the longitudinal trajectory optimization and closed-loop control of hypersonic glide 
	vehicles. 
    Rapid force and moment evaluations are achieved using a low-order aerodynamic model that captures essential hypersonic flow physics. The model is constructed through a combination of projection-based model order reduction and polynomial regression trained on high-dimensional computational fluid dynamics data.
    %
    The trajectory optimizer maximizes downrange distance subject to
	vehicle geometry, survivability limits (e.g.,~maximum dynamic pressure and stagnation heat rate), and mission-specific constraints.
    A closed-loop controller---grounded in the principles of linear time-varying model predictive control---then enforces these constraints dynamically within a tracking formulation.
    We demonstrate the framework on a representative re-entry trajectory that cannot be 
	successfully flown using open-loop control alone. Finally, Monte-Carlo-style randomized simulations under atmospheric density, aerodynamic coefficient, and initial-condition 
	perturbations confirm robust closed-loop tracking and constraint satisfaction.
\end{abstract}


\section{Introduction}
Multidisciplinary design analysis and optimization (MDAO) offers a powerful framework for accelerating the early stages of aircraft 
design by enabling multi-physics simulations and rapid design iterations to satisfy competing objectives~\cite{allison2014special}. 
This capability is particularly important for hypersonic vehicles, for which strong couplings among traditionally separate aerospace 
disciplines can render conventional sequential design approaches inadequate~\cite{coulter2023geometric}. Computationally efficient
MDAO is therefore an important enabler for the development of next-generation civilian and military hypersonic flight systems, 
including unpowered boost-glide hypersonic glide vehicles (HGVs) which are the focus of this work.

Existing HGV MDAO studies have largely focused on re-entry trajectory analysis using simplified models of hypersonic aerodynamics, 
often without accounting for closed-loop flight control~\cite{decker2023multidisciplinary, herrmann2025multidisciplinary, 
van2023feasibility, mackle2024developing, lock2025hypersonic, koirala2026trajectory}. Although such simplifications substantially 
reduce computational cost, they can increase the gap between the simulated and actual vehicle response and may consequently lead to 
inaccurate assessments of vehicle performance and operating limits. Addressing these discrepancies at later stages of the design 
process can require additional analysis and design iterations, thereby reducing the efficiency gained through MDAO. More fundamentally, an open-loop trajectory that satisfies prescribed mission requirements does not necessarily correspond to a dynamically feasible trajectory that obeys the limitations of physical flight. 
A physically realizable HGV trajectory must not only satisfy aerothermal and structural constraints, such as dynamic-pressure and 
thermal-loading limits, but must also be trackable by a closed-loop flight control system with finite control authority.

The distinction between trajectory-level feasibility and closed-loop trackability is particularly important for HGVs because of their 
inherently underactuated dynamics, limited aerodynamic control authority, and narrow operating margins near the boundaries of the safe
flight envelope. In an actual vehicle, the flight-state variables that characterize a trajectory, such as angle of attack and bank 
angle, are not 
direct control inputs. Rather, they evolve dynamically in response to commands applied through mechanical 
control surfaces and their associated actuators. These control inputs are themselves subject to physical constraints, including limits
on control-surface deflection and rate, as well as the finite control authority available for a given vehicle configuration. 
Consequently, a trajectory that is feasible with respect to the equations and constraints considered in trajectory optimization may 
not be dynamically realizable by the closed-loop vehicle.
In particular, the required evolution of the closed-loop flight state, which must accommodate uncertain dynamical effects due to modeling errors, external disturbances and inaccurate flight parameters, may exceed the available control authority and render the trajectory difficult or impossible to track.


These considerations motivate an MDAO framework in which aerodynamic modeling, trajectory optimization, and closed-loop flight control
are treated as tightly coupled components of a unified design process. For a prescribed HGV geometry, the framework developed in this work integrates three elements: a low-order aerodynamic model constructed from high-fidelity computational fluid dynamics (CFD) data 
and capable of representing control-surface deflections; a constrained trajectory optimization formulation that accounts for 
aerothermal and structural limits; and a closed-loop trajectory tracking strategy based on model predictive control (MPC). This 
integrated formulation enables assessment of both trajectory-level feasibility, defined by satisfaction of the prescribed mission 
objectives and physical constraints, and dynamic realizability, defined by the ability of the controlled vehicle to track the resulting
trajectory subject to its available control authority. 

\paragraph{Aerodynamic Modeling for MDAO:}
Accurate representation of hypersonic flow physics is essential for reliable MDAO of high-speed aerospace vehicles. High-fidelity 
representations of hypersonic flows are obtained through CFD solutions of the compressible Navier--Stokes equations subject to 
appropriate boundary conditions. However, even with modern high-performance computing resources, full-body CFD remains too 
computationally demanding for rapid MDAO, in which aerodynamic forces, moments, and their derivatives must be evaluated repeatedly 
during trajectory and control calculations. Consequently, most MDAO studies employ low-fidelity or semi-analytical ``control-oriented''
models that trade physical fidelity for computational efficiency through simplifying assumptions such as inviscid flow, ideal-gas 
behavior, or quasi-steady conditions. Representative approaches include Newtonian impact theories~\cite{coulter2023geometric, 
bonavita2026direct}, 
local surface inclination methods coupled with shock-expansion theory~\cite{decker2023multidisciplinary, herrmann2025multidisciplinary, lock2025hypersonic, 
atchison2026linking, koirala2026trajectory} and polynomial regression models fitted to inviscid CFD data~\cite{mackle2024developing, 
van2023feasibility, mackle2021understanding}.

Projection-based reduced-order models (PROMs) constructed from high-fidelity CFD data offer an alternative route to control-oriented 
aerodynamic modeling. Their use in HGV MDAO, however, remains limited in part because trajectory tracking requires an accurate 
representation of the aerodynamic response to moving control surfaces. Such geometry changes present challenges both for high-fidelity
CFD and for the construction of the resulting PROMs. CFD meshes must accommodate changing geometries while resolving complex flow 
phenomena, including shock--shock and shock wave/boundary-layer interactions. Maintaining mesh quality and connectivity, handling 
topological changes, and imposing time-dependent boundary conditions can require sophisticated computational techniques, including 
Arbitrary Lagrangian--Eulerian (ALE) formulations~\cite{farhat1995mixed, farhat2001discrete} with mesh 
deformation~\cite{degand2002three}, Chimera overset grids~\cite{steger1987use}, and embedded-boundary methods~\cite{farhat2014ale, 
ho2021discrete} combined with Adaptive Mesh Refinement (AMR)~\cite{borker2019mesh}. These challenges are compounded at the 
reduced-order level because changes in geometry and topology can alter the underlying solution manifold and make a fixed projection 
space less effective. Although recent work has begun to address these challenges within PROM-based 
approaches~\cite{balajewicz2014reduction, youkilis2025projection, grassle2019pod, little2024projection}, their efficient application 
to hypersonic flows with moving control surfaces remains challenging.

\paragraph{Trajectory Optimization and Dynamic Feasibility:}
HGVs generally exhibit substantially lower aerodynamic efficiency than conventional low-speed gliders. Maximum lift-to-drag 
ratios are typically on the order of $1$~\cite{lu2013gliding, lu2014entry}, compared with values one to two orders of magnitude higher
for unpowered low-speed aircraft. This limited aerodynamic efficiency constrains maneuverability and flight performance, making 
trajectory synthesis a strongly constrained optimal control problem. 
The trajectory must maximize mission objectives, such as downrange distance, while satisfying aerothermal and structural limits throughout re-entry~\cite{lu2014entry, lu2008predictor, 
liu2016entry, lu1998entry}. 
Through collocation and relaxation techniques, this infinite-dimensional optimal control problem can be 
transformed into a finite-dimensional nonlinear program (NLP) defined on a discrete time grid~\cite{Shaffer_JGCD_2007, liu2016entry, 
lu2025model, cangelosi2024simultaneous, JRCangelosi_2022a}.
%
However, such open-loop trajectory optimization does not by itself establish dynamic feasibility. The resulting trajectory 
may satisfy the prescribed mission objectives and trajectory-level constraints at discrete collocation points, but remain difficult or impossible for the vehicle
to track because of uncertain and unpredictable dynamic effects---e.g., unmodeled dynamics and modeling errors, external disturbances, inaccurate parameters---coupled with limited control authority.
Moreover, interpolation between 
discrete trajectory points does not guarantee that the resulting continuous-time trajectory is dynamically realizable by the 
controlled vehicle. 
Consequently, flight feasibility must be assessed not only at the trajectory level, but also through the closed-loop vehicle dynamics 
controlled by a strategy that respects the physical limitations of the available control surfaces and actuators as well as mission and survivability constraints. 

\paragraph{Closed-Loop Tracking and Control Constraints:}
HGV flight control is subject to actuator saturation and rate limits, limited control authority, and aerothermal and structural 
constraints. These constraints are often not explicitly incorporated into existing HGV flight control 
formulations~\cite{banerjee20161, banerjee2017l1, autenrieb2025quasi, autenrieb2025flight, liu2014backstepping, yu2017design}, and are
instead addressed through post-processing or heuristic modifications to prevent control saturation. Such interventions can degrade 
tracking performance and, in extreme cases, lead to loss of stability. Online trajectory reshaping can provide additional control 
authority, but may do so at the expense of the original mission objectives.

MPC provides a systematic framework for addressing these competing requirements by explicitly enforcing state and control constraints 
over a finite receding horizon~\cite{kohler2024analysis, rawlings2017model}. MPC has consequently been applied to HGV trajectory 
tracking under physical control and re-entry constraints~\cite{petersen2013model, patel2025reachable, williams2025integrated, 
bhattacharjee2025integrated, williams2026integrated}. A further limitation of several existing formulations is the treatment of 
flight-state variables, such as angle of attack or bank angle, as direct control 
inputs~\cite{patel2025reachable, yu2017design, luo2024reinforcement}. These quantities cannot 
be changed instantaneously because of vehicle rotational inertia and must instead evolve dynamically in response to physical control inputs, such as elevator, elevon, or stabilator deflections. The present work therefore distinguishes explicitly between 
flight-state variables and physical control inputs and models the longitudinal HGV dynamics as being driven by stabilator deflections through an actuator. 

\subsection{Contributions}

The contributions of this work are twofold. First, a modular MDAO framework is developed that couples HGV trajectory optimization with
closed-loop feedback control, thereby enabling both trajectory-level feasibility and dynamic realizability to be assessed within a 
unified formulation. Second, a hybrid low-order aerodynamic modeling strategy is developed that combines physics-based model reduction
with data-driven modeling to efficiently represent the effects of control-surface deflections without requiring a geometrically 
articulated reduced-order model. Although the present formulation focuses on longitudinal trajectories and downrange maximization, 
its modular structure allows it to be readily extended to three-dimensional trajectories and other mission objectives.

The two contributions are summarized as follows:
\begin{itemize} 
	\item \textit{Trajectory design and closed-loop control:} An efficient framework is developed for optimizing HGV trajectories subject to stagnation heat rate and dynamic pressure constraints and subsequently tracking the resulting trajectory 
	using linear time-varying model predictive control (LTV-MPC). The controller employs convex programming to compute the commanded flight controls while explicitly accounting for physical control constraints. The stagnation heat rate and 
	dynamic pressure limits are recast as velocity constraints and incorporated through a soft-constraint formulation to 
    eliminate the risk of MPC infeasibility. This formulation enables the dynamic realizability of optimized trajectories to be assessed directly through closed-loop simulation.  
	\item \textit{Hybrid low-order aerodynamic modeling:} A hybrid aerodynamic surrogate is developed that decouples the baseline 
		aerodynamics of the rigid, unarticulated HGV from the aerodynamic perturbations induced by control-surface deflections.
		The baseline flow physics are represented using a PROM constructed from high-fidelity CFD data on a stationary spatial
		mesh, while a multivariate polynomial regression model provides a data-driven correction for the effects of 
		control-surface deflections on the global aerodynamic force and moment coefficients. This architecture circumvents 
		the geometric and mesh-topology challenges associated with incorporating articulated control surfaces directly into 
		conventional PROMs while retaining the computational efficiency required for rapid trajectory optimization and closed-loop control.
\end{itemize}

\subsection{Notation}
In this work, $\vec{I}_n$ and $\vec{O}$ denote, respectively, an $n \times n$ identity matrix and a null matrix of appropriate 
dimensions. We denote the $n$-dimensional vector of ones by $\vec{1}_n$, and $\otimes$ denotes the Kronecker product. The first and 
second derivatives of $x$ with respect to time $t$ are denoted by $\dot{x}$ and $\ddot{x}$, respectively. We use $\mathbb{Z}_{\geq 0}$
to denote the set of non-negative integers and $\mathrm{diag}(\cdot)$ to denote the block-diagonal operation.

\section{Hypersonic Flight Modeling and Governing Equations}
\label{sec:Preliminaries}
This section presents the problem formulation used in the proposed framework. The focus is on the longitudinal motion of a parametric 
geometry representing a generic hypersonic glide vehicle~(HGV)~\cite{williams2025integrated}. The vehicle motion is described by a set of ordinary differential 
equations governing its kinematics and dynamics.

\subsection{HGV Equations of Motion}
The HGV kinematics are given by
\begin{align}
\dot{\chi} &= V \cos \gamma \label{eq:HGV_kinematics_downrange} \\
\dot{h} &= V \sin \gamma \label{eq:HGV_kinematics_altitude}
\end{align}
and the associated dynamics are described by
\begin{align}
\dot{V} &= -\frac{D}{m_a} - g(h) \sin \gamma \label{eq:HGV_dynamics_speed} \\
\dot{\alpha} &= \dot{\theta} - \frac{L}{m_a V}
+ \frac{g(h)}{V} \cos \gamma
- \frac{V \cos \gamma}{R_E + h} \label{eq:HGV_dynamics_AoA} \\
\dot{\gamma} &= \frac{L}{m_a V}
- \frac{g(h)}{V} \cos \gamma
+ \frac{V \cos \gamma}{R_E + h} \label{eq:HGV_dynamics_FPA} \\
\ddot{\theta} &= \frac{M_y}{I_y} .\label{eq:HGV_dynamics_pitch_rate}
\end{align}
Here, $\chi$ denotes the downrange distance, $h$ the altitude, $V$ the flight speed, $\alpha$ the angle of attack, $\gamma$ the flight
path angle, and $\theta$ the pitch angle. The quantities $m_a$ and $I_y$ denote the HGV mass and moment of inertia about its pitch
axis, respectively.

The aerodynamic loads---lift $L$, drag $D$, and pitch moment $M_y$---are given by
\begin{equation*} 
L = \frac{1}{2} \rho V^2 S C_L, \qquad D = \frac{1}{2} \rho V^2 S C_D, \qquad M_y = \frac{1}{2} \rho V^2 S \bar{c} C_{M_y}
\end{equation*}
where $C_L$, $C_D$, and $C_{M_y}$ denote the lift, drag, and pitch moment coefficients, respectively. The quantities $\bar{c}$ and $S$
denote the mean aerodynamic chord and wing reference area, respectively. The aerodynamic coefficients depend on the flight condition and the deflection angle of control surfaces, which in this work are stabilators (Section \ref{sec:HGVCG_CFD}). 
High-fidelity CFD simulations are used to generate a training aerodynamic database (Section \ref{sec:HGVCG_CFD}), from which the 
low-order model developed in Section~\ref{sec:Reduced-OrderModelingofAerodynamicForcesandMoments} provides efficient evaluations of 
the aerodynamic coefficients and constraints.

The gravitational acceleration is modeled as
\begin{equation*}
g(h) = \frac{\mu_E}{(R_E + h)^2}
\end{equation*}
where $\mu_E$ and $R_E$ denote the gravitational parameter and radius of Earth, respectively. The atmospheric density is modeled using
an exponential profile,
\begin{equation*}
\rho(h) = \rho_0 \exp(-a_h h)
\end{equation*}
where $\rho_0 = 1.225~\text{kg}/\text{m}^3$ and $a_h = 0.14/~\text{km}$.

Actuator effects on the stabilator deflection are incorporated through the linear actuator dynamics
\begin{equation*}
\dot{\delta} = \mathcal{L}(\delta,u)
\end{equation*}
where $\mathcal{L}(\delta,u)$ denotes a linear operator driven by the scalar control input $u \in \mathbb{R}$, which may represent either the commanded deflection angle computed by the trajectory optimizer or the control input generated by the flight controller.
While the linear dynamics can take many forms, we focus on first-order linear models in this work. For the numerical results in Section \ref{sec:NumericalResults}, a pure integrator acts as the actuator in trajectory computations (cf. Eq.~\eqref{eq:HGV_trajectory_actuator}), whereas a lag filter is used in closed-loop simulations with the controller (cf. Eq.~\eqref{eq:HGV_dynamics_actuator}).
%


\subsection{HGV Configuration and Aerodynamic Loads} \label{sec:HGVCG_CFD} 
\begin{figure}[!hbt]
\centering
\includegraphics[width=0.5\textwidth]{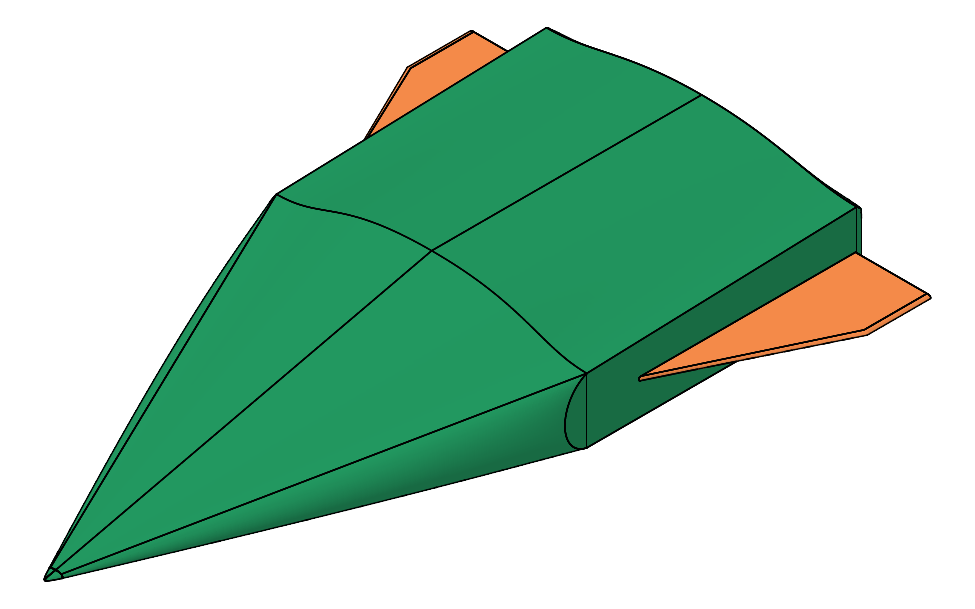}
\caption{Geometry of the HGV.}
\label{fig:HGV_geometry}
\end{figure}

The generic HGV geometry considered in this work is shown in Fig.~\ref{fig:HGV_geometry}~\cite{williams2025integrated}. The vehicle is
equipped with two stabilators (i.e., the fins shown in Fig.~\ref{fig:HGV_geometry}) for longitudinal flight control. The stabilators
are assumed to be cojoined, such that their angular deflections, denoted by $\delta$, are identical about the vehicle's longitudinal
body axis. The relevant geometric and inertial parameters are~\cite{williams2025integrated}
\begin{equation*}
m_a = 1,000~\text{kg}, \qquad I_y = 247~\text{kg}\,\text{m}^2, \qquad \bar{c} = 3.6~\text{m}, \qquad S = 4.4~\text{m}^2, \qquad
\delta \in [-15^\circ,15^\circ] 
\end{equation*} 


In this work, an aerodynamic database is created through CFD simulations capturing the effects of stabilator deflections \cite{williams2025integrated, williams2026integrated}. The flow is modeled as a perfect gas and assumed to be laminar, with the flow field governed by the compressible
Navier--Stokes equations. The laminar assumption is justified by the high-altitude flight conditions considered here, for which the
typical Reynolds number, based on the mean aerodynamic chord $\bar{c}=3.6~\text{m}$, is of the order of $6\times 10^5$. Radiative
equilibrium is also assumed, with an emissivity of $\epsilon=0.85$. The aerodynamic loads are obtained by advancing the flow-field
solution to steady state. 
Under these assumptions, steady-state flow fields are generated using US3D~\cite{candler2015development} which is an unstructured finite-volume method that solves the weak formulation of the compressible Navier–Stokes equations. For these simulations, automated surface and volume meshes are generated using LINK3D~\cite{link3d_mesh}, and the grid-morphing tool Multi-Mesh~\cite{candler2015development} is used to modify the mesh according to 
the prescribed stabilator deflection. This mesh-based treatment of control-surface articulation preserves the mesh connectivity across
deflection angles while reducing the computational cost of transitioning between stabilator configurations and enabling rapid 
re-convergence of the CFD solution as the deflection angle changes~\cite{williams2025integrated}.



\subsection{HGV Trajectory Optimization} 
\label{sec:GuidanceSynthesis}
The trajectory optimization problem is formulated as a finite-horizon nonlinear optimal control problem and and solved numerically using a flipped Legendre–Gauss–Radau collocation discretization and
the Ipopt optimization algorithm~\cite{JRCangelosi_2022a, LTBiegler_2010a,AWaechter_LBiegler_2006a}.
Let $t\in[t_0,t_f]$ denote the mission time interval, where $t_0=0$ without loss of generality 
and $t_f$ is a decision variable. The dynamic pressure and stagnation heat rate are defined as
\begin{equation*}
    q_d(h,V) := \frac{1}{2}\rho(h)V^2, \qquad q_s(h,V) := C_s\sqrt{\rho(h)}V^3
\end{equation*}
%
where $C_s$ is a constant. We have $C_s=37.356$ when $q_s$ is expressed in MW/m$^2$~\cite{ul2015optimal}.
These quantities are constrained along the HGV trajectory according to
\begin{equation} \label{eq:path_constraints}
    q_d(h,V) \leq q_{d_{\mathrm{max}}}, \qquad q_s(h,V) \leq q_{s_{\mathrm{max}}}
\end{equation}
where $q_{d_{\mathrm{max}}}$ and $q_{s_{\mathrm{max}}}$ denote the maximum allowable dynamic pressure and stagnation heat rate, respectively.

The resulting optimal control problem is expressed as
\begin{align}
    & \max_{\vec{z},u,t_f} && \chi(t_f) \notag \\
    & \text{subject to} && \eqref{eq:HGV_kinematics_downrange} - \eqref{eq:HGV_dynamics_pitch_rate}, \quad
    \dot{\delta} = \mathcal{L}_1(\delta,u), \label{eq:trajectory_optimization} \\
    & && \eqref{eq:path_constraints}, \quad \alpha \in [\alpha_{\mathrm{min}},\alpha_{\mathrm{max}}], \quad
    \delta \in [\delta_{\mathrm{min}},\delta_{\mathrm{max}}], \quad t_f \in [t_{\mathrm{min}},t_{\mathrm{max}}], \quad
    h(t_f) \in [h_{\mathrm{min}},h_{\mathrm{max}}] \notag
\end{align}
where $\vec{z}= \begin{bmatrix}
    \chi & h & V & \alpha & \gamma & \dot{\theta} & \delta
\end{bmatrix}^\text{T}$ denotes the vector of HGV motion variables, and the operator $\mathcal{L}_1(\delta,u)$ represents a particular realization of the actuator dynamics; it is a pure integrator for our numerical results in Section \ref{sec:NumericalResults} (see Eq.~\eqref{eq:HGV_trajectory_actuator}). 
Note that Eq.~\eqref{eq:trajectory_optimization}
defines a generic trajectory optimization problem for hypersonic gliding applications. The objective and constraints can be modified 
as needed for specific applications (see the discussion in Section~\ref{sec:Reduced-OrderModelingofAerodynamicForcesandMoments}).

In this work, trajectory optimization is performed using the formulation in Eq.~\eqref{eq:trajectory_optimization}, with downrange distance
maximized subject to the HGV equations of motion, terminal altitude constraints, bounds on dynamic pressure and stagnation heat rate, and box constraints on the state variables. 

The infinite-dimensional optimal control problem is discretized using Radau pseudospectral collocation~\cite{garg2010unified} and 
converted into a finite-dimensional optimization problem 
(see~\cite{JRCangelosi_2022a, LTBiegler_2010a} for details). The resulting NLP is solved in Pyomo 
using IPOPT \cite{AWaechter_LBiegler_2006a} as the optimizer and \texttt{ma57} as the linear solver within \texttt{IPOPT}~\cite{JRCangelosi_2022a}.
The optimized trajectory therefore consists of a set of $(\vec{z},u)$ tuples defined on a relatively sparse time grid, as described in 
Section~\ref{sec:NumericalResults}. Although the collocation solution can be evaluated on a finer grid, interpolation is required for 
trajectory tracking and for maintaining the dynamic feasibility of the optimized trajectory between the computed data points. 
Consequently, the closed-loop tracking performance depends in part on the interpolation procedure used; this aspect is discussed in 
Section~\ref{sec:NumericalResults}.

\section{Reduced-Order Modeling of Aerodynamic Forces and Moments}  
\label{sec:Reduced-OrderModelingofAerodynamicForcesandMoments}
Evaluating high-fidelity aerodynamic loads acting on an HGV must be computationally efficient to support rapid trajectory optimization
and 
closed-loop control. However, conventional Navier--Stokes solvers are prohibitively expensive for the many-query 
evaluations required in these applications. To address this challenge, this section introduces a hybrid aerodynamic surrogate 
framework that decouples the baseline vehicle aerodynamics from the perturbations induced by control-surface deflections.

The framework combines two complementary components:
\begin{enumerate}
    \item A PROM that captures the high-fidelity flow physics of the rigid, unarticulated baseline airframe.
    \item A multivariate polynomial regression model that acts as a data-driven correction layer, mapping control-surface deflections 
	    to variations in the global aerodynamic force and moment coefficients.
\end{enumerate}

The two components exploit complementary mathematical properties. PROMs reduce the underlying governing equations while retaining a 
representation of the flow field, thereby allowing arbitrary quantities of interest (QoIs) to be evaluated without retraining. 
Data-driven regression models, in contrast, efficiently map a small set of inputs to predefined scalar outputs without repeatedly 
solving the underlying partial differential equations, but do not retain an explicit representation of the flow physics.

A key challenge in applying conventional PROMs to this problem is the geometric articulation associated with the control surfaces. In 
CFD and fluid-structure interaction applications, time-dependent control-surface deflections are commonly handled using ALE mesh 
deformation~\cite{degand2002three}, Chimera overset grids~\cite{steger1987use}, or embedded-boundary methods~\cite{farhat2014ale, 
ho2021discrete} combined with AMR~\cite{borker2019mesh}. These approaches can alter the mesh topology, nodal correspondence, and 
discrete operators on which conventional projection-based reduction relies. Recent projection-based methods have begun to address 
embedded boundaries~\cite{balajewicz2014reduction, youkilis2025projection} and space-adapted or adaptively refined 
grids~\cite{grassle2019pod, little2024projection}; however, computationally efficient reduction frameworks that can accommodate their 
coupled execution remain an active area of research, particularly for highly energetic and strongly coupled hypersonic flows.

The hybrid strategy developed here circumvents these challenges by superimposing a data-driven correction onto a physics-based PROM of
the unarticulated baseline flow, which is defined on a stationary spatial mesh. Snapshot collection, offline construction, and online 
evaluation of the baseline PROM are performed using the AERO-F~\cite{li2022machine} flow solver on a stationary mesh corresponding to 
the rigid, unarticulated HGV configuration. High-fidelity snapshot data for varying control surface or stabilator deflections are generated separately using US3D~\cite{candler2015development} (see Section \ref{sec:HGVCG_CFD}). 

The hybrid architecture is motivated not only by the specific trajectory optimization problem considered here, but also by its 
potential generality. In the present application, the optimization problem~\eqref{eq:trajectory_optimization} depends on a small 
number of integrated scalar quantities derived from the global aerodynamic coefficients. Consequently, a standalone data-driven 
surrogate could, in principle, provide the required inputs to the optimization and control calculations. The hybrid formulation, 
however, retains the field-based representation of the PROM while using data-driven corrections to account efficiently for 
control-surface articulation. This feature becomes increasingly important for more complex vehicle optimization problems in which 
constraints may depend on localized, transient flow quantities that evolve along the HGV trajectory. For example, during a high-energy
pull-up maneuver, an active constraint may depend on a localized turning envelope at a prescribed load factor and dynamic pressure, 
whereas during a constant-dynamic-pressure glide segment, different criteria may become relevant, such as maintaining localized 
laminar-flow conditions or limiting the backface temperature of the thermal protection system below a material-dependent degradation 
threshold. Such applications require efficient evaluation of transient spatio-temporal field QoIs and the ability to activate or 
modify constraints as the flight condition evolves. A purely data-driven formulation would generally require separate surrogate 
models for each prescribed set of QoIs, whereas the field-based PROM can provide multiple QoIs from a common reduced representation.

\subsection{Hybrid Aerodynamic Surrogate Architecture}
\label{sec:hybrid_framework_arch}
The overarching strategy is based on an additive decomposition of the total aerodynamic coefficients. Separating the baseline fluid
dynamics, represented on a stationary mesh, from the aerodynamic perturbations induced by control-surface deflections eliminates the 
need for online mesh morphing.

In a general multi-actuator setting, the total aerodynamic force and moment coefficient vector, $\mathbf{C}_{\mathrm{total}} \in
\mathbb{R}^6$, is expressed as an additive superposition
\begin{equation}
	\mathbf{C}_{\mathrm{total}}(\boldsymbol{\mu}, \boldsymbol{\delta}) = \mathbf{C}_{\mathrm{baseline}}(\mathbf{\boldsymbol{\mu}})
	+ \Delta \mathbf{C}(\boldsymbol{\mu}, \mathbf{\boldsymbol{\delta}})
	\label{eq:superposition_general}
\end{equation}
where $\boldsymbol{\mu} = \begin{bmatrix}
    h & V & \alpha
\end{bmatrix}^\text{T}$ represents the kinematic state vector, 
and $\boldsymbol{\delta} =
\begin{bmatrix}
    \delta_1 & \delta_2 & \dots & \delta_{n_\delta}
\end{bmatrix}^\text{T}$ 
contains the deflection angles. The term
$\Delta \mathbf{C}(\boldsymbol{\mu}, \boldsymbol{\delta})$ represents the combined control correction layer.

When individual control surfaces are physically isolated---such as the twin stabilators separated by the main body in the present
HGV configuration (Section~\ref{sec:HGVCG_CFD})---spatial aerodynamic decoupling is expected to hold well. In this case,
$\Delta \mathbf{C}(\boldsymbol{\mu}, \boldsymbol{\delta})$ reduces to a sum of independent surface corrections,
$\sum_{i=1}^{n_\delta} \Delta \mathbf{C}_i(\boldsymbol{\mu}, \delta_i)$. When multiple adjacent control surfaces exhibit
mutual aerodynamic interference, however, $\Delta \mathbf{C}(\boldsymbol{\mu}, \boldsymbol{\delta})$ naturally incorporates
the resulting cross-surface coupling terms.

This general additive formulation offers two key benefits.
\begin{enumerate}
    \item \textit{Grid Stationarity:} The high-dimensional baseline $\mathbf{C}_{\mathrm{baseline}}(\boldsymbol{\mu})$ is evaluated
	    strictly on a stationary spatial mesh through projection-based reduction, thereby avoiding dynamic boundary updates.
    \item \textit{Control Derivatives:} 
    Linearizing $\Delta \mathbf{C}(\boldsymbol{\mu}, \boldsymbol{\delta})$ about a reference deflection $\boldsymbol{\delta} = \boldsymbol{\delta}_c$ yields the state-dependent control Jacobian $\mathbf{B}_{\mathrm{aero}}(\boldsymbol{\mu}, \boldsymbol{\delta}_c) = \frac{\partial \Delta \mathbf{C} }{\partial \boldsymbol{\delta}} \Big|_{\boldsymbol{\delta} = \boldsymbol{\delta}_c} \in \mathbb{R}^{6 \times n_\delta}$, whose columns are the control derivatives of the aerodynamic force and moment coefficients required for downstream control synthesis.
\end{enumerate}


For the longitudinal dynamics considered in this work (Section~\ref{sec:HGVCG_CFD}), pitch control is provided by cojoined stabilators that
operate symmetrically under a single scalar deflection angle $\delta$ ($n_\delta = 1$). Accordingly, Eq.~\eqref{eq:superposition_general} specializes to
\begin{equation}
	\mathbf{C}_{\mathrm{total}}(\boldsymbol{\mu}, \delta) = \mathbf{C}_{\mathrm{baseline}}(\boldsymbol{\mu}) + \Delta
	\mathbf{C}(\boldsymbol{\mu}, \delta)
	\label{eq:superposition_longitudinal}
\end{equation}
where $\mathbf{C}_{\mathrm{baseline}}$ represents the unarticulated baseline aerodynamics ($\delta = 0^\circ$) through a PROM
(Section~\ref{sec:prom_baseline}), and $\Delta \mathbf{C}(\boldsymbol{\mu}, \delta)$ represents the continuous control correction
layer obtained through multivariate polynomial regression (Section~\ref{sec:poly_correction}).

\subsection{Projection-Based Model Order Reduction for the Baseline Geometry}
\label{sec:prom_baseline}
Conventional high-dimensional models (HDMs) solve the parameterized, discretized governing equations
\begin{equation}
	\mathbf{r}(\mathbf{w}(\boldsymbol{\mu}); \boldsymbol{\mu}) = \mathbf{0}
	\label{eq:HDM}
\end{equation}
over a high-dimensional state space $\mathbf{w} \in \mathbb{R}^{N_\text{HDM}}$, where $\boldsymbol{\mu} = \begin{bmatrix}
    h & V & \alpha
\end{bmatrix}^\text{T} \in \mathcal{D}$
represents a parameter vector in the flight parameter domain $\mathcal{D}$. 
The high-dimensionality translates into a high computational burden and PROMs alleviate this computational burden by 
approximating the high-dimensional parametric state vector through a low-dimensional mapping
\begin{equation*}
	\mathbf{w}(\boldsymbol{\mu}) \approx g(\mathbf{q}(\boldsymbol{\mu}))
\end{equation*}
where $\mathbf{q}(\boldsymbol{\mu}) \in \mathbb{R}^{n}$ ($n \ll N_\text{HDM}$) denotes a vector of generalized coordinates. Depending 
on the reduction framework, $g: \mathbb{R}^{n} \rightarrow \mathbb{R}^{N_\text{HDM}}$ may represent either a linear subspace spanned
by a global reduced-order basis (ROB)~\cite{rathinam2003new}, or a nonlinear manifold~\cite{barnett2022quadratic, barnett2023neural, 
de2026nonlinear}.

To address the slow decay of the Kolmogorov $n$-width~\cite{pinkus2012n} of the parametric solution manifold in hypersonic convective
flow regimes, we adopt a localized approach that represents the simplest nonlinear extension of a global linear PROM: a 
piecewise-affine parametrization of the solution manifold $g(\mathbf{q})$ constructed by clustering snapshot data across the 
parameter domain $\mathcal{D}$~\cite{amsallem2012b, grimberg2021mesh}
\begin{equation}
	\label{eq:subspace}
	\mathbf{w}(\boldsymbol{\mu}) \approx g_k\big(\mathbf{y}^{(k)}(\boldsymbol{\mu})\big) = \mathbf{w}_{\mathrm{ref}}^{(k)} +
	\mathbf{V}^{(k)} \mathbf{y}^{(k)}(\boldsymbol{\mu})
\end{equation}
Here, $g_k$ defines the localized affine mapping for cluster $k \in \{1, \dots, n_c\}$, $\mathbf{w}_{\mathrm{ref}}^{(k)} \in
\mathbb{R}^{N_\text{HDM}}$ is the reference cluster offset state, $\mathbf{V}^{(k)} \in \mathbb{R}^{N_\text{HDM} \times n_k}$ 
contains the localized basis vectors ($n_k \ll N_\text{HDM}$), and $\mathbf{y}^{(k)}(\boldsymbol{\mu}) \in \mathbb{R}^{n_k}$ 
represents the active localized generalized coordinates for a given parameter point $\boldsymbol{\mu}$.

Substituting the localized piecewise-affine approximation~\eqref{eq:subspace} into the HDM residual~\eqref{eq:HDM} and projecting the
result onto a localized low-dimensional left subspace defined by $\mathbf{W}^{(k)} \in \mathbb{R}^{N_\text{HDM} \times n_k}$ yields the
nonlinear Petrov-Galerkin PROM for cluster $k$
\begin{equation}
	\label{eq:PROM}
	\left(\mathbf{W}^{(k)}(\boldsymbol{\mu})\right)^T \mathbf{r}\left(\mathbf{w}_{\mathrm{ref}}^{(k)} + \mathbf{V}^{(k)}
	\mathbf{y}^{(k)}(\boldsymbol{\mu}); \boldsymbol{\mu}\right) = \mathbf{0}
\end{equation}

For complex CFD problems, Petrov-Galerkin projections $\big(\mathbf{W}^{(k)}(\boldsymbol{\mu}) \neq \mathbf{V}^{(k)}\big)$ generally 
provide greater numerical stability than standard Galerkin projections~\cite{carlberg2011, grimberg2020}. Specifically, choosing the 
localized left-projection matrix as $\mathbf{W}^{(k)}(\boldsymbol{\mu}) = \mathbf{J}^{(k)}(\boldsymbol{\mu}) \mathbf{V}^{(k)}$, where
$\mathbf{J}^{(k)}(\boldsymbol{\mu}) = \partial \mathbf{r} / \partial \mathbf{w}$ is the Jacobian of the high-dimensional residual 
evaluated at the localized state $\mathbf{w}_{\mathrm{ref}}^{(k)} + \mathbf{V}^{(k)} \mathbf{y}^{(k)}(\boldsymbol{\mu})$ for parameter
point $\boldsymbol{\mu}$, yields the least-squares Petrov-Galerkin (LSPG) method~\cite{carlberg2011, carlberg2013gnat}. Under this 
formulation, solving the PROM system~\eqref{eq:PROM} is mathematically equivalent to solving the local subspace minimum residual 
problem in the Euclidean norm
\begin{equation*}
	\min_{\mathbf{y}^{(k)}(\boldsymbol{\mu}) \in \mathbb{R}^{n_k}} \left \| \mathbf{r}\left(\mathbf{w}_{\mathrm{ref}}^{(k)} +
	\mathbf{V}^{(k)} \mathbf{y}^{(k)}(\boldsymbol{\mu}); \boldsymbol{\mu}\right) \right\|_2^2
\end{equation*}
All variant models developed in this work, including both the global baseline and the localized configurations, consistently use this
LSPG framework.

To maximize computational efficiency for online trajectory queries, the localized PROM in \eqref{eq:PROM} is further hyperreduced using
the energy-conserving sampling and weighting (ECSW) method~\cite{farhat2014dimensional, farhat2015structure, chapman2017accelerated}.
ECSW constructs a sparse, optimized subset of mesh elements---a ``reduced mesh''---and computes corresponding non-negative weights
through a constrained least-squares formulation. In analogy with classical cubature or numerical quadrature rules, these weights scale
the local residual contributions of the sampled elements to approximate the integrated effect of the full computational domain.
Rather than evaluating the residual over the entire CFD mesh, the hyperreduced formulation restricts all nonlinear operator evaluations
to this reduced element set. This targeted evaluation alleviates the primary computational bottleneck of PROMs, namely the repeated
lifting and projection of high-dimensional nonlinear terms at every iteration or time step. It is worth noting that this hyperreduced
formulation is formally a hyperreduced PROM (HPROM); however, for notational simplicity, it is referred to herein as a PROM, with the
understanding that ECSW is implicitly applied within the evaluation of the reduced system.

Because physical boundary articulation alters nodal connectivity, operator structure, and grid alignment, this localized LSPG-PROM is
evaluated strictly on the unarticulated baseline airframe ($\delta = 0^\circ$). Aerodynamic load perturbations induced by 
control-surface deflections are instead represented through the additive data-driven correction layer in 
Section~\ref{sec:poly_correction}.

\subsection{Polynomial Operator Corrections for Control-Surface Deflections}
\label{sec:poly_correction}
To evaluate aerodynamic loads for $\delta \neq 0$, 
a secondary surrogate layer predicts the continuous aerodynamic load coefficient
correction $\Delta \mathbf{C}(\boldsymbol{\mu}, \boldsymbol{\delta})$ defined in Eq.~\eqref{eq:superposition_general}. Multivariate polynomial regression is fit to high-fidelity CFD data to learn this mapping relative to the unarticulated baseline PROM across the 
allowable flight envelope.

For the single degree-of-freedom longitudinal pitch control benchmark analyzed here ($n_\delta = 1$, $\boldsymbol{\delta} = \delta$),
the surrogate maps the state $\boldsymbol{\mu} = \begin{bmatrix}
    h & V & \alpha
\end{bmatrix}^\text{T}$ 
and deflection $\delta$ to scalar corrections for lift, drag, and pitching moment coefficients, respectively denoted by $\Delta C_L^{\mathrm{poly}}$, $\Delta C_D^{\mathrm{poly}}$ and $\Delta C_{M_y}^{\mathrm{poly}}$ where superscript `poly' designates the use of polynomial regression in this work. The correction term is given by
\begin{equation*}
    \Delta \mathbf{C}^{\mathrm{poly}}(\boldsymbol{\mu}, \delta) = \begin{bmatrix} \Delta C_L^{\mathrm{poly}}(h,V,\alpha,\delta) \\ 
    \Delta C_D^{\mathrm{poly}}(h,V,\alpha,\delta) \\ \Delta C_{M_y}^{\mathrm{poly}}(h,V,\alpha,\delta) \end{bmatrix}
\end{equation*}
The total reconstructed coefficients are evaluated from Eq.~\eqref{eq:superposition_longitudinal} as
\begin{equation*}
    C_X(\boldsymbol{\mu}, \delta) = C_X^{\mathrm{PROM}}(\boldsymbol{\mu}) + \Delta C_X^{\mathrm{poly}}(\boldsymbol{\mu}, \delta), 
	\quad \text{for } X \in \{L, D, M_y\}
\end{equation*}

For multi-actuator configurations ($n_\delta > 1$), this data-driven correction layer is not restricted by spatial decoupling 
assumptions. By training $\Delta \mathbf{C}^{\mathrm{poly}}$ directly on multi-variable deflection data 
$(\delta_1, \dots, \delta_{n_\delta})$, the multivariate polynomial naturally learns nonlinear aerodynamic interference and 
cross-coupling between adjacent control surfaces. Grounding $\Delta C_X^{\mathrm{poly}}$ in closed algebraic form provides smooth, 
explicit derivatives for 
control synthesis (see Section~\ref{sec:LTV-MPCDesignforTracking:IGCofHGVs}) while bypassing online mesh adaptations.

\subsection{Operational Envelope Sampling and Offline Dataset Generation}
The hybrid surrogate framework is trained through a sequence of complementary offline data-generation and modeling stages. The PROM 
baseline is constructed from high-dimensional flow-field snapshots of the unarticulated vehicle, whereas the additive multivariate 
polynomial model represents the aerodynamic corrections induced by control-surface articulation. The offline pipeline therefore 
proceeds in three stages. First, a coarse four-dimensional $(h,V,\alpha,\delta)$ database is used to construct a smooth analytical 
aerodynamic model for trajectory generation and to delineate the physical flight envelope. Second, this envelope is used to define a 
targeted three-dimensional $(h,V,\alpha)$ sampling domain at $\delta=0^\circ$, within which the high-fidelity HDM simulations for 
the PROM baseline are performed. Third, a separate four-dimensional high-fidelity dataset is used to identify the polynomial 
corrections associated with control-surface deflections. The following describes these stages and the sampling strategies 
associated with each. \\

\textit{Stage 1.} The first stage establishes the physical region over which high-fidelity data will subsequently be required. To this end, a family 
of representative longitudinal flight trajectories is first generated. These paths are initialized near the upper atmospheric 
boundary of the flight regime, where the initial state conditions are uniquely defined by combinations of altitude ($h_0$), 
velocity ($V_0$), and flight path angle ($\gamma_0$). The trajectory generator employs the pseudospectral optimal control formulation 
described in Section~\ref{sec:GuidanceSynthesis}. 
Because 
the associated gradient-based NLP 
framework requires continuous, analytical representations of the vehicle's aerodynamic coefficients rather than discrete database 
lookups, the aerodynamic model used for trajectory generation must satisfy strict differentiability and regularity requirements to 
avoid numerical stagnation or solver divergence.

\begin{figure}[!hbt]  
	\centering  
	\begin{subfigure}[t]{0.495\linewidth}  
		\includegraphics[width=1\textwidth]{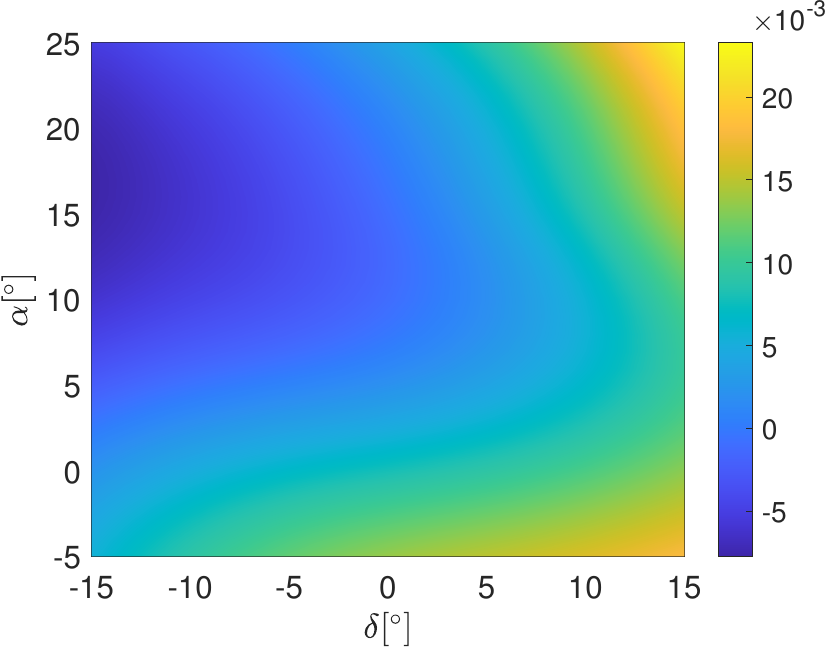}  
		\caption{Pitch moment coefficient ($C_{M_{y}}$)}  
		\label{fig:NA_Moment_Coeff}  
	\end{subfigure}  
	\begin{subfigure}[t]{0.495\linewidth}  
		\includegraphics[width=1\textwidth]{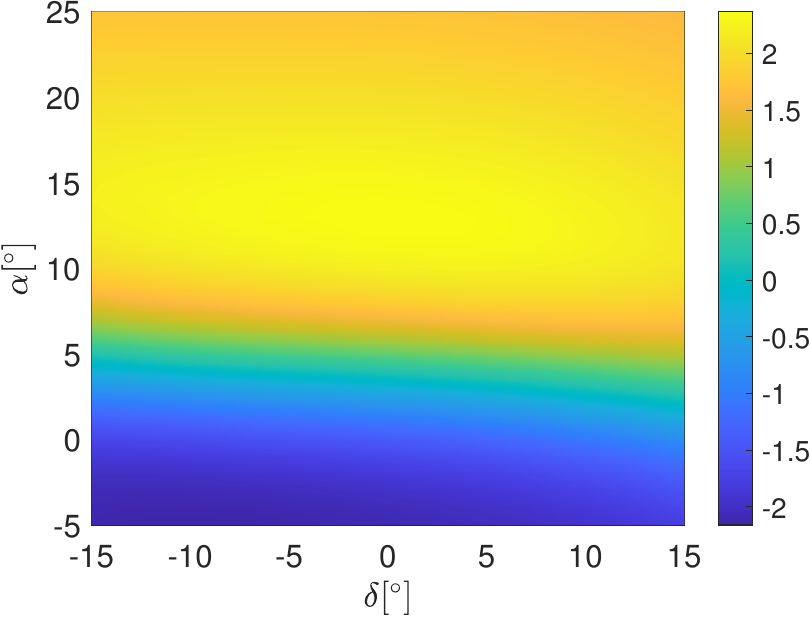}  
		\caption{Lift-to-drag ratio ($C_L/C_D$)} \label{fig:NA_Lift_over_Drag}  
	\end{subfigure}  
	\begin{subfigure}[t]{0.495\linewidth}  
		\includegraphics[width=1\textwidth]{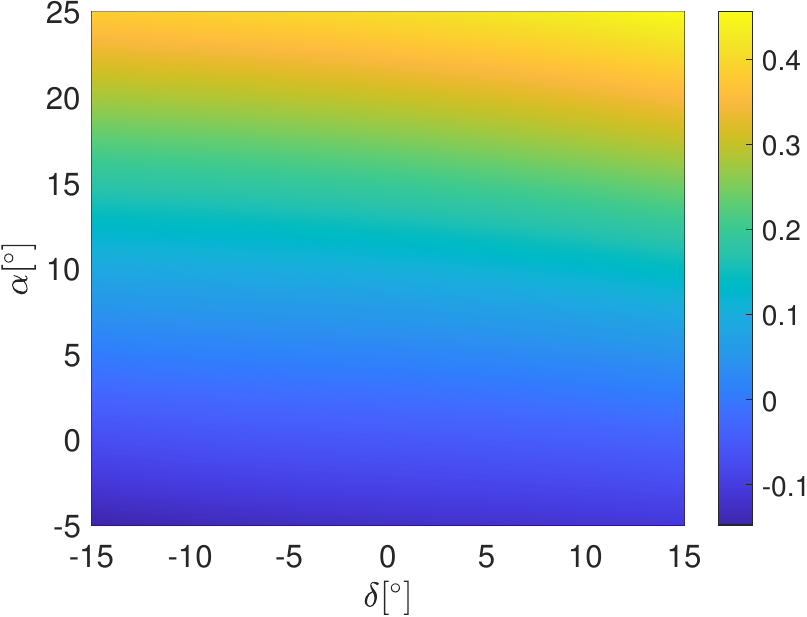}  
		\caption{Lift coefficient ($C_L$)}  
		\label{fig:NA_Lift_Coeff}  
	\end{subfigure}  
	\begin{subfigure}[t]{0.495\linewidth}  
		\includegraphics[width=1\textwidth]{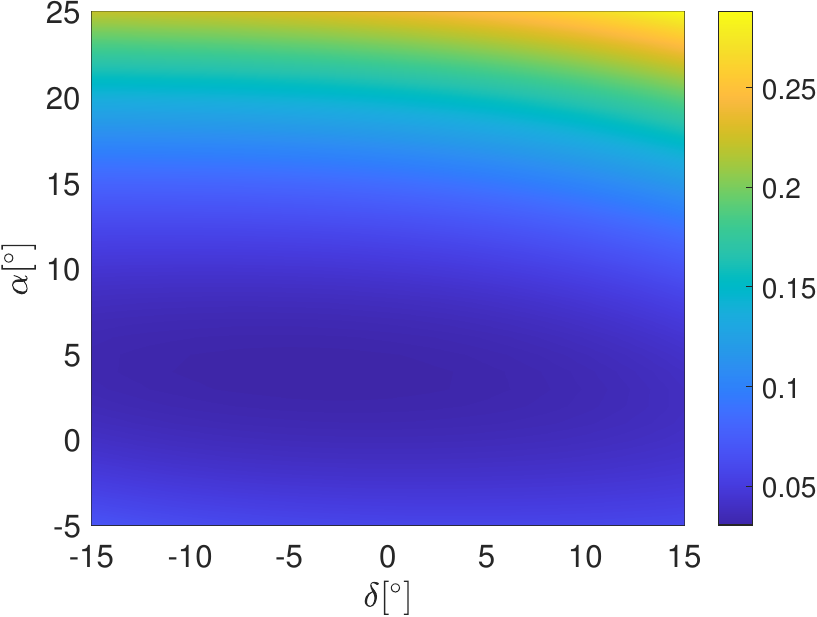}  
		\caption{Drag coefficient ($C_D$)}  
		\label{fig:NA_Drag_Coeff}  
	\end{subfigure}  
	\caption{Aerodynamic coefficients and lift-to-drag ratio from US3D versus $\alpha$ and $\delta$ at $(h,V) = (40~\text{km},
	4~\text{km/s})$.}
\label{fig:CFD_aero_coeffs} 
\end{figure}

Constructing such a continuous analytical model introduces a clear engineering trade-off. The representation must be sufficiently 
smooth to satisfy the trajectory solver's regularity requirements, while the underlying database must remain computationally 
inexpensive to generate before the high-fidelity snapshot campaign begins. To balance these competing demands, a preliminary, coarse 
database of aerodynamic forces and moments is generated on a four-dimensional $(h,V,\alpha,\delta)$ grid spanning a broad, 
conservative operational envelope based on historical HGV flight data. The domain spans altitudes $h \in [20, 80]\text{ km}$ and 
velocities $V \in [2, 5]\text{ km/s}$ to safely encompass the primary atmospheric glide and pull-up corridors, while the angles of 
attack $\alpha \in [-5^\circ, 25^\circ]$ and control surface deflection angles $\delta \in [-15^\circ, 15^\circ]$ represent the 
expected physical limits required for longitudinal motion. The corresponding aerodynamic coefficients and lift-to-drag ratios 
computed on this grid are illustrated in Fig.~\ref{fig:CFD_aero_coeffs} as functions of $\alpha$ and $\delta$ at a specified 
$(h,V)$ 
pair. Anchoring the pipeline on this sparse grid minimizes upfront computational costs while providing the 
foundational data required to construct a differentiable aerodynamic representation.

The discrete outcomes of this coarse database are then regressed into global multivariate least-squares polynomials to obtain the 
smooth aerodynamic representation required by the trajectory solver. Let $m_h, m_V, m_\alpha,$ and $m_\delta$ denote the maximum 
polynomial degrees corresponding to each independent variable in the sequence of the defined parameter space. The analytical 
polynomial approximant for any given total aerodynamic coefficient $C_X^{\mathrm{poly}}$ is formulated as
\begin{equation} 
	C_X^{\mathrm{poly}} (h, V, \alpha, \delta) = \sum_{\mathclap{\substack{ d_h: 0 \leq d_h \leq m_h, \\  
	d_V: 0 \leq d_V \leq m_V, \\ d_\alpha: 0 \leq d_\alpha \leq m_\alpha, \\ d_\delta: 0 \leq d_\delta \leq m_\delta \\  
	d_h + d_V + d_\alpha + d_\delta \leq \max \{m_h,m_V,m_\alpha,m_\delta\} }}} c_{d_h, d_V, d_\alpha, d_\delta} h^{d_h} 
	V^{d_V} \alpha^{d_\alpha} \delta^{d_\delta}  
	\label{eq:poly} 
\end{equation} 
where $c_{d_h, d_V, d_\alpha, d_\delta}$ are the regressed coefficients. The final constraint on the summation indices limits 
the total combined degree of the polynomial and thereby controls the order of the cross-terms.

\begin{figure}[!hbt] 
	\centering 
	\begin{subfigure}[t]{0.495\linewidth} 
		\centering 
		\includegraphics[width=1\textwidth]{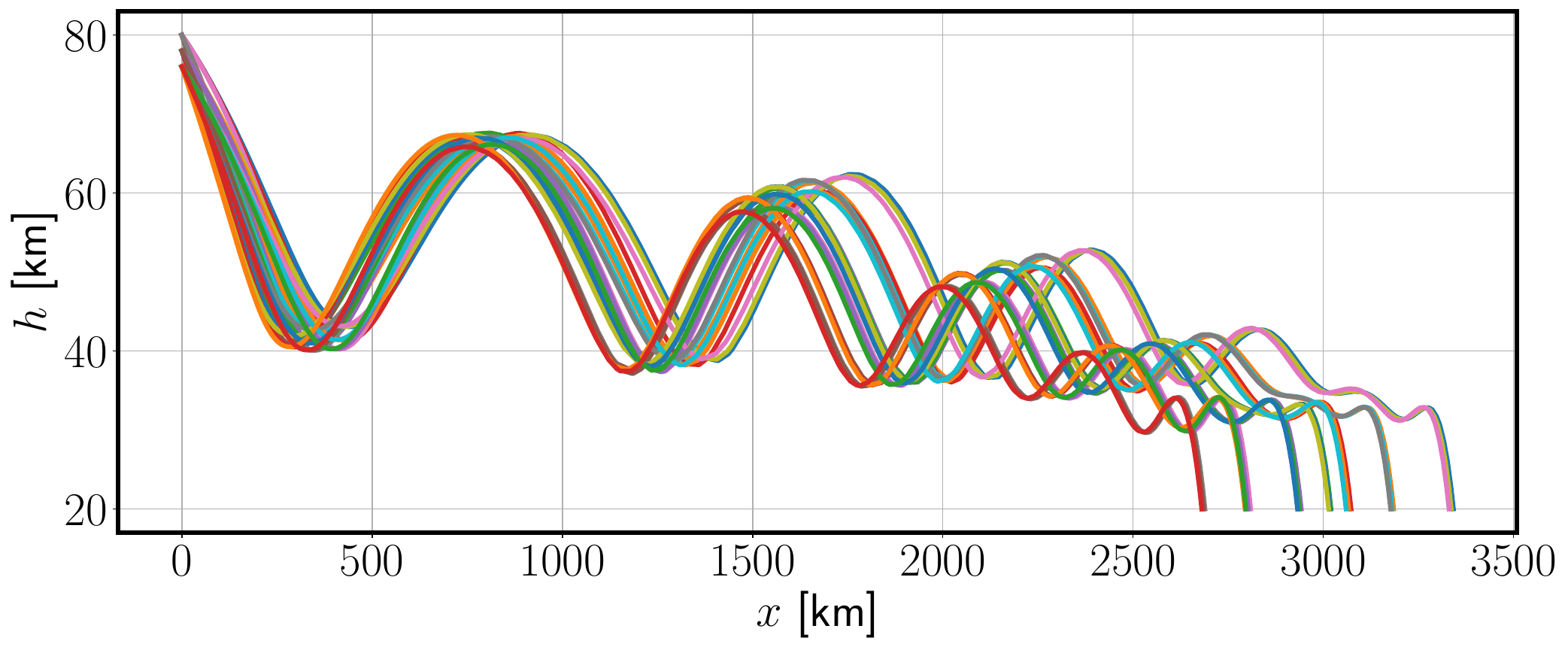} 
		\caption{Altitude} 
	\end{subfigure} 
	\hfill 
	\begin{subfigure}[t]{0.495\linewidth} 
		\centering 
		\includegraphics[width=1\textwidth]{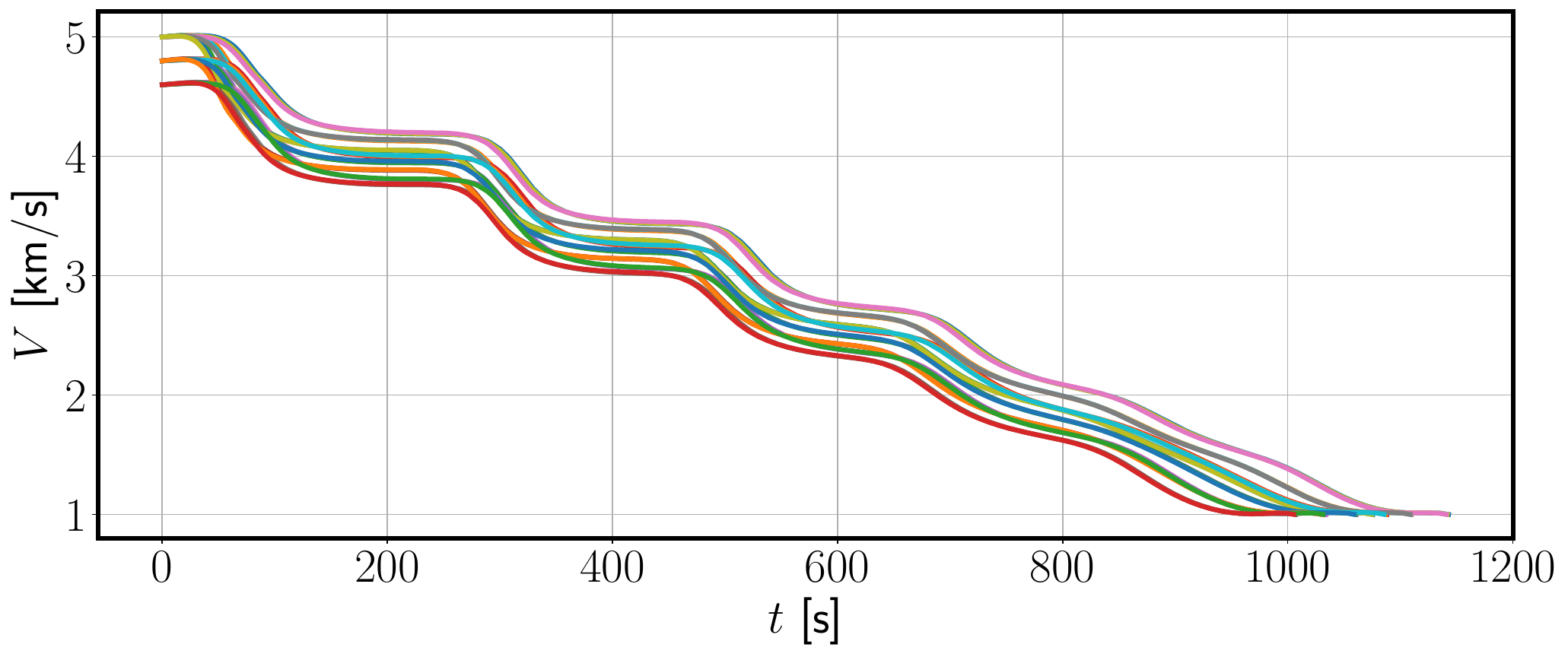} 
		\caption{Velocity} 
	\end{subfigure} 
	 
	\begin{subfigure}[t]{0.495\linewidth} 
		\centering 
		\includegraphics[width=1\textwidth]{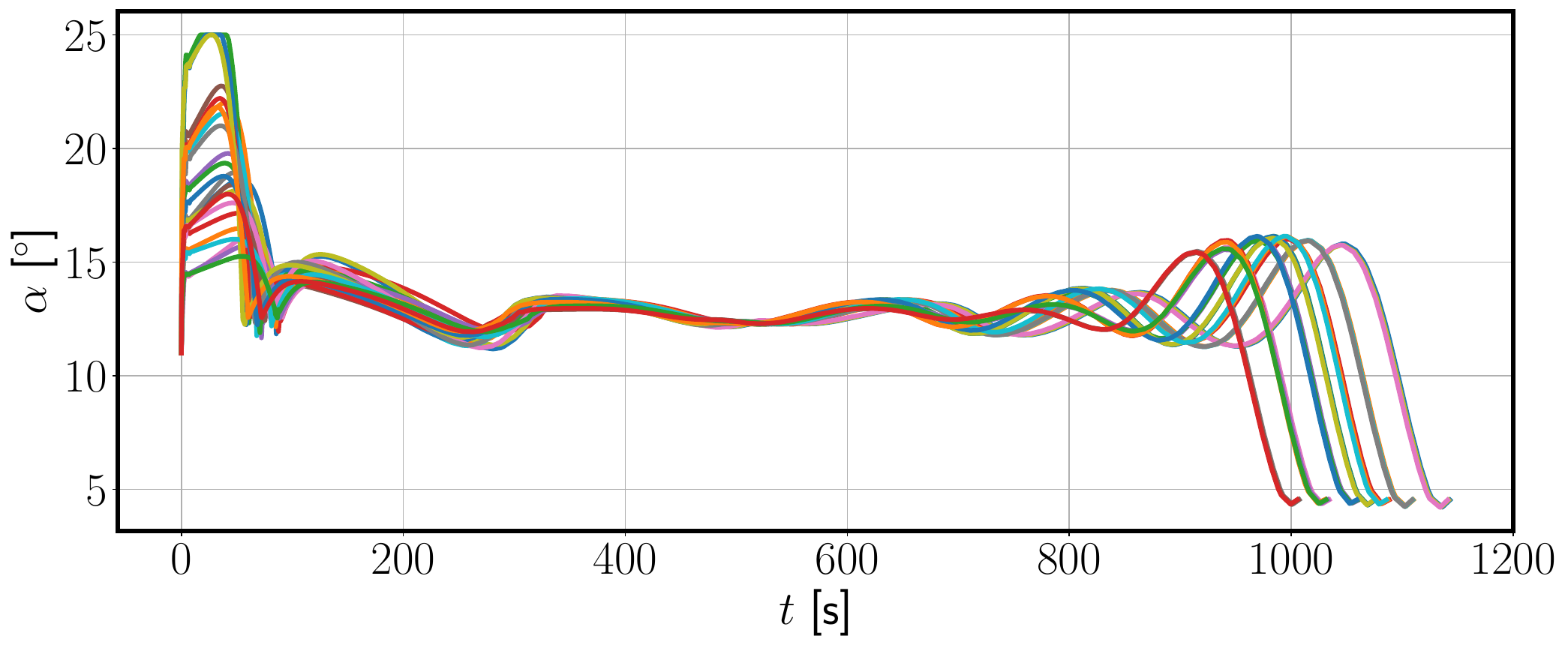} 
		\caption{Angle of attack} 
	\end{subfigure} 
	\caption{Generated trajectory histories across varying initial flight conditions used to define the high-fidelity training  
	envelope.} 
	\label{fig-trajbundle} 
\end{figure}

In this work, an initial truncation degree of $(m_h, m_V, m_\alpha, m_\delta) = (1, 1, 3, 3)$ is employed, reflecting lower-order 
variations over the global kinematic states alongside higher-order behavior across the aerodynamic control states.
The resulting analytical model is then used to generate the representative trajectories under the operational controls and constraints detailed in Section~\ref{sec:GuidanceSynthesis}. Because these trajectories are used exclusively to delineate the physical boundaries of the 
flight envelope, a high level of absolute aerodynamic accuracy is not required at this stage. Instead, regularized differentiability 
is the overriding priority. Fig.~\ref{fig-trajbundle} displays the resulting altitude, velocity, angle of attack, and deflection angle 
time histories for a bundle of generated trajectories initialized at altitudes $h_0 \in \{76, 78, 80\}\text{ km}$, velocities 
$V_0 \in \{4.6, 4.8, 5.0\} \text{ km/s}$, and flight path angles 
$\gamma_0 \in \{-8.0^\circ, -6.0^\circ, -4.0^\circ\}$. \\

\textit{Stage 2.} The completed trajectory histories now provide the basis for defining the training domain of the second stage. Their envelopes 
identify the region of the $(h,V,\alpha)$ space in which the vehicle actually operates and where high-fidelity flow-field data are 
therefore required. Because the baseline PROM represents the unarticulated vehicle configuration, the control surface deflection is 
held fixed at the baseline condition ($\delta = 0^\circ$), reducing the training domain from four to three dimensions.

The resulting three-dimensional training domain $\mathcal{D}$ is roughly defined by the union of three rectangular subregions in the 
altitude-velocity plane, namely $[30, 50]\text{ km} \times [1.5, 2.5]\text{ km/s}$, 
$[40, 60]\text{ km} \times [2.0, 4.5]\text{ km/s}$, and 
$[60, 70]\text{ km} \times [3.5, 4.5]\text{ km/s}$. Each subregion is evaluated across a wide angle-of-attack envelope spanning 
$\alpha \in [2^\circ, 20^\circ]$ to provide robustness against potential deviations from the nominal trajectories. This targeted 
domain consequently defines the region in which the high-fidelity snapshots for the baseline PROM are collected.

The high-fidelity snapshot campaign is designed to provide the data required for the subsequent construction of the global and 
localized PROMs. The localized PROM relies on piecewise-affine subspace approximations constructed by compressing high-dimensional 
solution snapshots via singular value decomposition (SVD), a process fundamentally linked to the POD method of 
snapshots~\cite{sirovich1987}. 
HDM simulations are therefore evaluated at a prescribed set of parameter sampling points strictly within the defined trajectory 
envelope hyper-rectangle. Beyond the physical boundaries of the parameter domain, the choice of sampling strategy exerts a profound 
influence on both the offline construction efficiency and online accuracy of the resulting PROM. While adaptive sampling techniques, 
such as residual-based greedy algorithms, are frequently favored to minimize snapshot generation, a structured, gridded sampling 
approach is adopted here. This choice embeds a priori physical knowledge of the flow regime into the data collection process, 
rendering the offline computational cost and resolution of the snapshot ensemble fully predictable.

\begin{figure}[!hbt] 
	\centering 
	\includegraphics[width=0.75\textwidth]{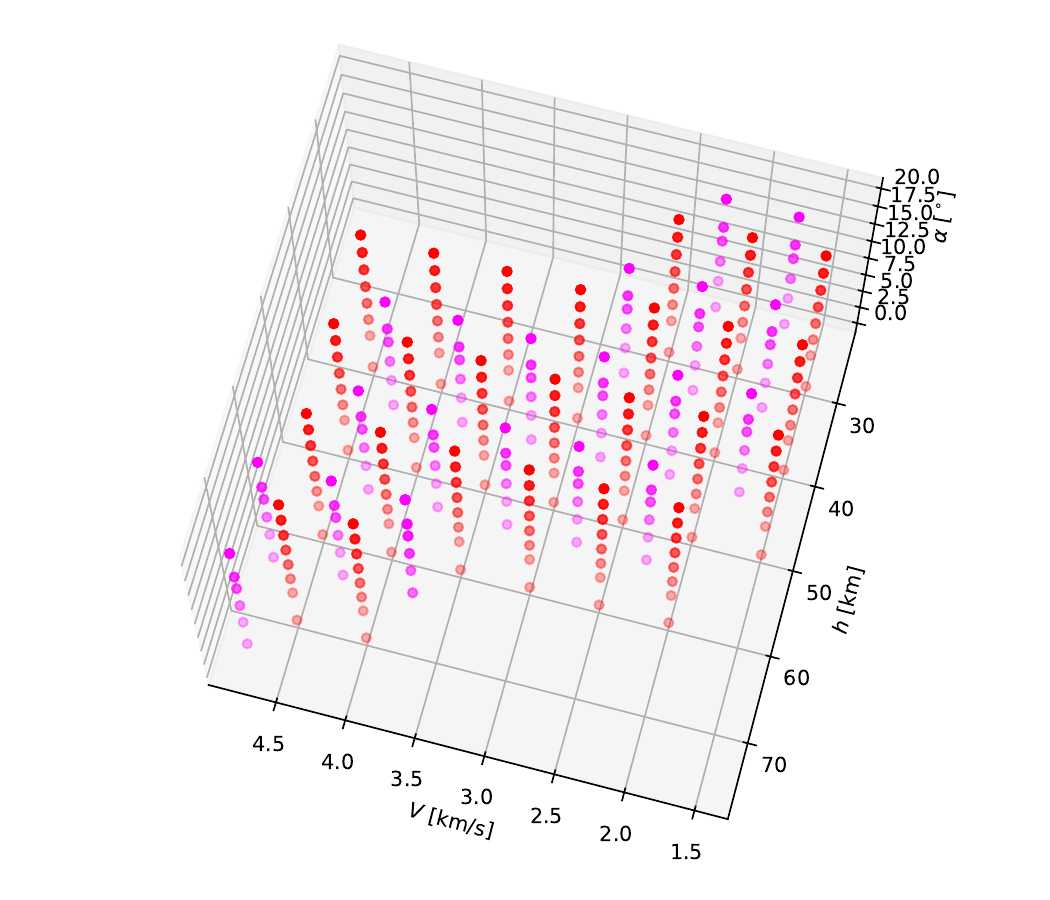} 
	\caption{Sampling points selected for the construction of the localized PROMs.} 
	\label{fig-romsamples} 
\end{figure}

To determine the appropriate resolution of this sampling grid, a series of PROMs is first constructed along one-dimensional 
parameter sweeps to assess reduction accuracy as a function of the grid spacing of each individual parameter. Based on these 
preliminary simulations, the multidimensional sampling topography displayed in Fig.~\ref{fig-romsamples} is adopted. This design 
consists of two uniformly spaced grids in the velocity and altitude dimensions, combined with an irregularly spaced grid in the 
angle of attack. The irregular spacing focuses on the $\alpha \in [10^\circ, 16^\circ]$ range, which corresponds to the operational 
envelope that the vehicle follows for the majority of its generated flight trajectory (see Fig.~\ref{fig-trajbundle}c). Restricting 
the grid points strictly to the boundaries of the previously identified parameter domain of interest yields a total of 363 
high-fidelity sampling locations.

A steady-state, laminar CFD simulation is performed at each sampling point using the AERO-F HDM formulation, with freestream 
conditions prescribed by the respective altitude, velocity, and angle of attack. This offline procedure demands substantial 
computational resources, as each high-fidelity evaluation requires solving the governing compressible Navier-Stokes equations on a 
highly resolved volume mesh consisting of approximately 5.7 million nodes and 33.8 million tetrahedral elements. The resulting 
snapshot ensemble provides the high-dimensional data required to construct the global and localized PROMs described subsequently. \\

\textit{Stage 3.} The third stage of the offline pipeline is intentionally separated from the baseline PROM snapshot campaign. Rather than resolving the 
full high-dimensional flow field for every control-surface configuration, a separate four-dimensional high-fidelity dataset is 
generated to characterize the aerodynamic perturbations induced by control-surface articulation. These simulations provide the data required to construct the additive multivariate polynomial correction model, with the unarticulated condition ($\delta=0^\circ$) 
serving as the reference configuration. The two datasets therefore play distinct roles in the hybrid surrogate. The first provides 
the high-dimensional flow-field information required by the PROM baseline, while the second characterizes the control-surface-induced 
aerodynamic corrections that are added to that baseline.

\subsection{Baseline PROM Construction and Predictive Validation}
\label{sec:database}
Once generated, the raw field solutions from this intensive data collection campaign are compiled into a snapshot ensemble, from which
a global ROB of dimension 362 is extracted via SVD~\cite{sirovich1987}. This ROB is first used to construct a global LSPG PROM with an 
affine approximation, which provides a baseline for assessing the subsequent localized formulation. The latter is constructed by 
partitioning the snapshot ensemble into overlapping clusters and building an LSPG PROM for each cluster, thereby yielding a nonlinear,
piecewise-linear approximation.

Although evaluating the resulting non-hyperreduced steady-state global PROM is significantly faster than querying the HDM, it still 
requires considerable computational effort because the high-dimensional discretized PDE residuals and their Jacobians must be 
repeatedly projected onto the reduced space over the original, millions-of-elements computational grid. As stated in 
Section~\ref{sec:prom_baseline}, hyperreduction is therefore first applied to this global structure via the ECSW method, restricting 
the evaluation and projection of the residuals and Jacobians to a sparse subset of the original mesh cells. In this steady-state
implementation, the sparse ECSW reduced mesh is trained using the leading 30 terms of the residual Jacobians~\cite{tezaur2022robust}, 
evaluated at a 30-snapshot subset of the snapshot collection, with a non-negative least-squares tolerance of $3 \times 10^{-4}$.

The snapshot ensemble is subsequently partitioned into four overlapping clusters via a $k$-means algorithm based on state-space 
distance, and an LSPG PROM is constructed for each cluster, resulting in four localized PROMs. The localization strategy is motivated 
by two primary considerations. First, from an approximation-theoretic perspective, this partitioning transforms the global affine 
reduction into a nonlinear, piecewise-linear subspace approximation that, as already stated, effectively mitigates the global 
Kolmogorov $n$-width barrier inherent to highly convective flow regimes. Second, from an implementation standpoint, localization 
restricts the dimension of the active ROB during online execution. Because certain online computational costs scale quadratically 
with the dimension of the ROB, the smaller localized basis sizes provide significant performance benefits over the global baseline. 
Table~\ref{table-romcosts} presents a comparative breakdown of these preprocessing and execution costs, with all metrics evaluated on 
the same Linux cluster.

\begin{table}[!h] 
	\centering 
	\caption{Computational cost comparison between global and localized PROM variants.} 
	\label{table-romcosts} 
	\begin{tabular}{lccccc} 
		\hline\hline 
		Method & \multicolumn{2}{c}{Offline Preprocessing} & & \multicolumn{2}{c}{Online Evaluation} \\ 
		\cmidrule{2-3} \cmidrule{5-6} & Core Count & Wall-Clock Time (s) & & Core Count & Wall-Clock Time (s) \\ 
		\hline 
		Global PROM     & 480 &   22,963.51 & & \phantom{0}48  & \phantom{00}4.5 \\ 
		Localized PROMs & 480 &   26,243.83 & & \phantom{0}48  & \phantom{00}1.9 \\ 
		\hline\hline 
	\end{tabular} 
\end{table}

\begin{figure}[!hbt] 
	\centering 
	\includegraphics[width=0.75\textwidth]{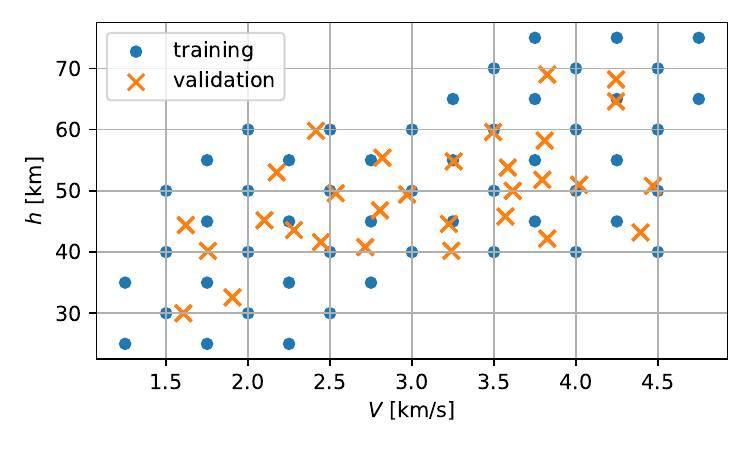} 
	\caption{Spatial distribution and alignment of the chosen validation points relative to the training grid within the 
	parameter space envelope.}
	\label{fig-validationp} 
\end{figure}

To rigorously assess generalizability, a validation set consisting of 30 altitude-velocity pairs is selected randomly from within the 
parameter domain of interest (Fig.~\ref{fig-validationp}). Each pair is combined with four discrete angles of attack ($\alpha \in 
\{8^\circ, 11^\circ, 13^\circ, 16^\circ\}$) chosen to sample the primary flight envelope. None of these validation conditions are 
present in the training set used to construct the underlying reduced bases.

HDM solutions are computed at these 120 validation points to serve as ground-truth references for evaluating the global and localized 
PROMs. Given that the integrated aerodynamic coefficients represent the primary QoIs for trajectory optimization, performance is 
assessed using their relative and absolute errors. Letting $\mathbf{C}^{\mathrm{PROM}}$ and $\mathbf{C}^{\mathrm{HDM}}$ denote the 
vectors containing a specific aerodynamic coefficient across all 120 validation points, the relative error is computed using the 
standard Euclidean norm as $\|\mathbf{C}^{\mathrm{PROM}} - \mathbf{C}^{\mathrm{HDM}}\|_2 / \|\mathbf{C}^{\mathrm{HDM}}\|_2$, while the
maximum error is reported as the absolute maximum discrepancy $\max |\mathbf{C}^{\mathrm{PROM}} - \mathbf{C}^{\mathrm{HDM}}|$.

The error metrics summarized in Table~\ref{table-romvalidation} demonstrate that all reduced-order variants deliver high accuracy for 
the lift and drag coefficients, alongside adequate precision for the pitching moment coefficient.

\begin{table}[!h] 
	\centering 
	\caption{Relative (Rel) and maximum (Max) PROM errors evaluated over a 120-point validation set for different aerodynamic 
	coefficients.} 
	\label{table-romvalidation} 
	\begin{tabular}{l c c c c c c c c} 
		\hline\hline 
		Method & \multicolumn{2}{c}{$C_L$} & & \multicolumn{2}{c}{$C_D$} & & \multicolumn{2}{c}{$C_{M_y}$} \\ 
		\cmidrule{2-3} \cmidrule{5-6} \cmidrule{8-9} 
		& Rel      & Max     & & Rel      & Max     & & Rel      & Max     \\ 
		\hline 
		Global PROM     & 0.5\% & 0.0040 & & 0.9\% & 0.0020 & & 5.6\% & 0.0004 \\ 
		Localized PROMs & 0.4\% & 0.0019 & & 0.9\% & 0.0028 & & 5.5\% & 0.0002 \\ 
		\hline\hline 
	\end{tabular} 
\end{table}

\begin{figure}[!hbt] 
\centering
\begin{subfigure}[t]{0.415\linewidth}
\includegraphics[width=1\textwidth]{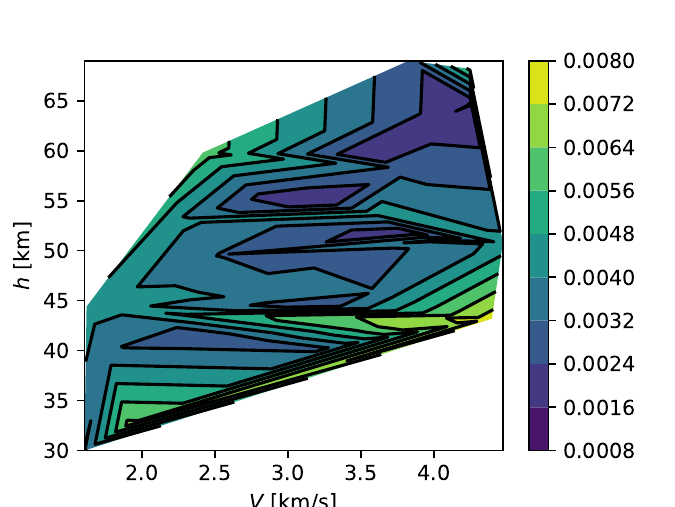} 
\caption{Relative $C_L$ Error} 
\end{subfigure}
\begin{subfigure}[t]{0.415\linewidth}
\includegraphics[width=1\textwidth]{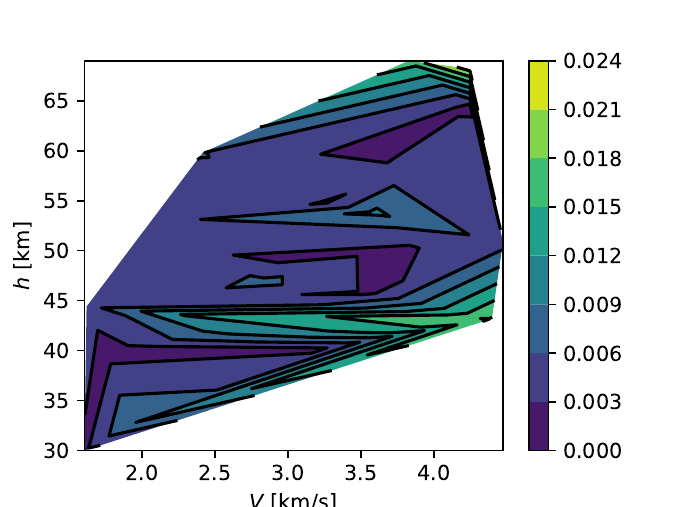} 
\caption{Relative $C_D$ Error}
\end{subfigure}
\begin{subfigure}[t]{0.415\linewidth}
\includegraphics[width=1\textwidth]{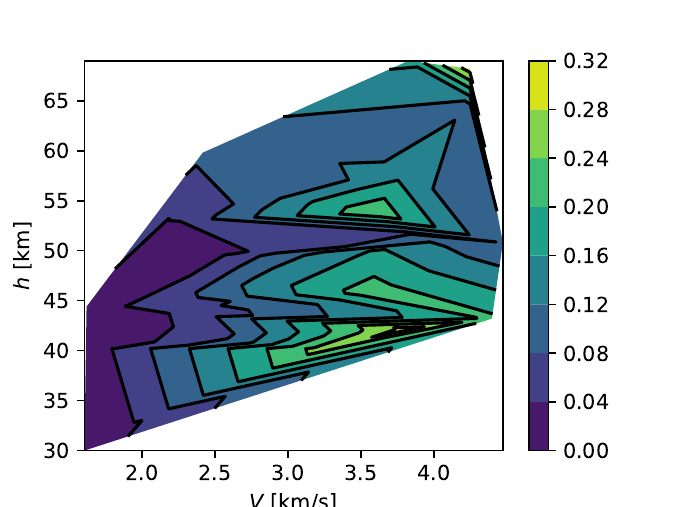}
\caption{Relative $C_{M_y}$ Error} 
\end{subfigure}
\caption{Contour plots of localized PROM relative errors for the aerodynamic coefficients $C_L$, $C_D$, and $C_{M_y}$ over the 
	validation space.} 
\label{fig-err_c} 
\end{figure}

To further illustrate the error distribution across the operational envelope, Fig.~\ref{fig-err_c} presents contour plots of the 
localized PROM relative errors for the lift, drag, and pitching moment coefficients, ordered from left to right. These errors are 
evaluated across the four sampled validation angles of attack for each altitude-velocity pair. The contours reinforce the high 
predictive accuracy achieved for the lift and drag coefficients throughout the parameter domain. While the relative error of the 
pitching moment coefficient exhibits localized amplification, this behavior is primarily driven by its small absolute baseline values 
rather than a significant loss of absolute predictive fidelity.

\subsection{Multivariate Regression Fitting and Expressivity Validation}
The high-fidelity simulations generated for the control-surface deflections are used to fit a multivariate least-squares polynomial 
regression following the functional form in \eqref{eq:poly}. This regression models the aerodynamic coefficient perturbations induced 
by control-surface articulation relative to the unarticulated baseline configuration ($\delta = 0^\circ$). To maintain parity across 
the two data channels, the size of this dataset is chosen to be comparable to the number of HDM evaluations used to construct the PROM 
baseline. Specifically, a total of 525 high-fidelity training simulations are performed on a structured parameter grid comprising 
altitudes $h \in \{20, 40, 70\}\text{ km}$ at velocities $V \in \{2.5, 3, 3.5, 4\}\text{ km/s}$, and altitudes 
$h \in \{20, 50, 80\}\text{ km}$ at velocities $V \in \{4.5, 5\}\text{ km/s}$. Each altitude-velocity pair is evaluated over a 
wide angle-of-attack envelope, $\alpha \in \{-5^\circ, 5^\circ, 10^\circ, 15^\circ, 25^\circ\}$, and a control-deflection range, 
$\delta \in \{-15^\circ, -5^\circ, 0^\circ, 5^\circ, 15^\circ\}$. To assess whether the polynomial models possess sufficient 
expressivity to capture the resulting localized aerodynamic features, an artificial neural network (NN) regression is also implemented 
as an unconstrained performance benchmark. The multilayer perceptron consists of two hidden layers with 40 nodes each and 
hyperbolic tangent ($\tanh$) activation functions and is trained using a sequential combination of Adam and 
Broyden-Fletcher-Goldfarb-Shanno (BFGS) optimization algorithms.

The results are summarized in Table~\ref{table-deflectionmodel}, where the reported errors are evaluated for the aerodynamic 
coefficient perturbations rather than for the coefficients themselves. Polynomial degrees 3 and 4 provide sufficient expressivity to 
capture the perturbation data, although the NN achieves a closer fit to the training set. The degree-5 polynomial, in contrast, 
exhibits clear overfitting, as evidenced by the substantial degradation in test-set accuracy. Accordingly, a degree-4 polynomial 
model is adopted below for the deflection-induced perturbations.

\begin{table}[!h] 
	\centering 
	\small 
	\caption{Training and test set regression accuracy metrics for the isolated aerodynamic coefficient deltas ($\Delta C_L$, 
	$\Delta C_D$, $\Delta C_{M_y}$) across varying polynomial truncation degrees alongside a baseline neural network.} 
	\label{table-deflectionmodel} 
	\begin{tabular}{lcccccccccccccc} 
		\hline\hline 
		Method & \multicolumn{6}{c}{Training Set} & & \multicolumn{6}{c}{Test Set} \\ 
		\cmidrule{2-7} \cmidrule{9-14} 
		& \multicolumn{2}{c}{$\Delta C_L$} & \multicolumn{2}{c}{$\Delta C_D$} & \multicolumn{2}{c}{$\Delta C_{M_y}$} & 
		& \multicolumn{2}{c}{$\Delta C_L$} 
		& \multicolumn{2}{c}{$\Delta C_D$} & \multicolumn{2}{c}{$\Delta C_{M_y}$} \\ 
		\cmidrule{2-3} \cmidrule{4-5} \cmidrule{6-7} \cmidrule{9-10} \cmidrule{11-12} \cmidrule{13-14} 
		& Rel & Max & Rel & Max & Rel & Max & & Rel & Max & Rel & Max & Rel & Max \\ 
		\hline Degree 2 & 16.4\% & 0.0109 & 16.2\% & 0.0086 & 19.9\% & 0.0047 & & 16.0\% & 0.0117 & 15.2\% & 0.0086 
		& 17.9\% & 0.0050 \\ 
		Degree 3 & 11.3\% & 0.0063 & \phantom{0}7.3\% & 0.0044 & \phantom{0}9.2\% & 0.0022 & & 12.3\% & 0.0069 
		& \phantom{0}7.7\% & 0.0048 & 10.3\% & 0.0022 \\ 
		Degree 4 & \phantom{0}2.8\% & 0.0022 & \phantom{0}4.2\% & 0.0023 & \phantom{0}2.6\% & 0.0008 & & \phantom{0}3.9\% 
		& 0.0034 & \phantom{0}5.8\% & 0.0032 
		& \phantom{0}3.7\% & 0.0012 \\ 
		Degree 5 & \phantom{0}2.2\% & 0.0019 & \phantom{0}1.5\% & 0.0012 & \phantom{0}1.9\% & 0.0006 & & 52.3\% & 0.0186 
		& 33.0\% & 0.0087 & 47.8\% & 0.0057 \\ 
		NN       & \phantom{0}0.1\% & 0.0001 & \phantom{0}0.2\% & 0.0002 & \phantom{0}0.2\% & 0.0001 & & \phantom{0}4.3\% 
		& 0.0045 & \phantom{0}4.3\% & 0.0035 & 
		\phantom{0}2.2\% & 0.0013 \\ 
		\hline\hline 
	\end{tabular} 
\end{table}

\subsection{Integrated Reconstructed Accuracy and Superposition Validation}
The total reconstructed aerodynamic coefficients are evaluated using the additive decomposition framework defined in 
Eq.~\eqref{eq:superposition_longitudinal}, together with the same database of four localized PROMs outlined in 
Section~\ref{sec:database}. The total error of the superposed framework reflects contributions from both the baseline PROM, reported 
in Table~\ref{table-romvalidation}, and the data-driven polynomial deflection correction layer, reported in 
Table~\ref{table-deflectionmodel}.

To validate the surrogate predictions under coupled aerodynamic and control-surface deflection conditions, the reconstructed 
coefficients are benchmarked against independent high-fidelity US3D data. The validation envelope comprises two representative flight 
conditions, with the following sampling:
\begin{itemize} 
	\item Altitude and speed pairs at $h = 50\text{ km}$, $V = 2.5\text{ km/s}$ and $h = 40\text{ km}$, $V = 3.5\text{ km/s}$.
	\item Sampled angles of attack $\alpha \in \{8^\circ, 11^\circ, 13^\circ, 16^\circ\}$.  
	\item A sweep of 31 discrete stabilator deflection angles ranging from $\delta = -15^\circ$ to $\delta = 15^\circ$ in 
		$1^\circ$ increments.
\end{itemize}

The use of the US3D dataset as an external reference introduces a minor baseline disparity arising from localized numerical differences
between the underlying HDMs. Specifically, AERO-F~\cite{li2022machine} is used to generate the baseline HDM snapshots, whereas US3D is
used to generate the deflection deltas. Consequently, the two HDMs exhibit slight differences even at the undeflected baseline 
condition ($\delta = 0^\circ$).

Despite this cross-code discrepancy, the integrated hybrid surrogate demonstrates close agreement with the high-fidelity reference, 
yielding relative errors of $3.5\%$ for lift ($C_L$), $2.1\%$ for drag ($C_D$), and $0.9\%$ for the pitching moment ($C_{M_y}$), 
averaged across all eight distinct flight test conditions.

\begin{figure}[!hbt]
\centering
\begin{subfigure}[t]{0.495\linewidth}
\includegraphics[width=1\textwidth]{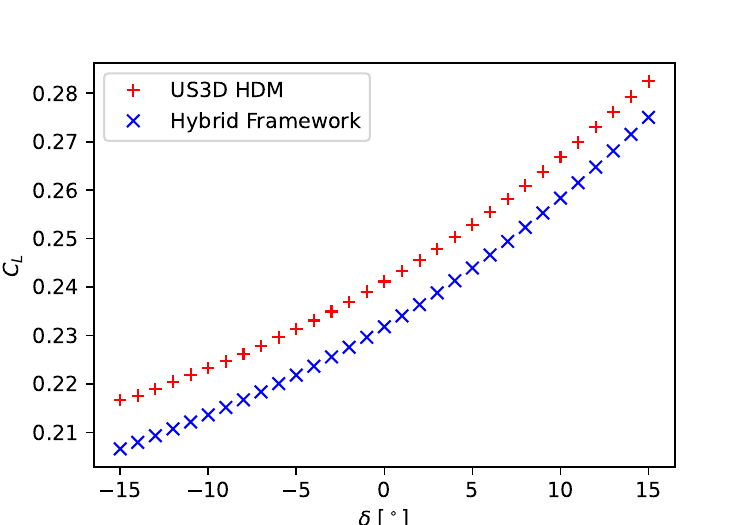}
\caption{Lift coefficient}
\end{subfigure}
\begin{subfigure}[t]{0.495\linewidth}
\includegraphics[width=1\textwidth]{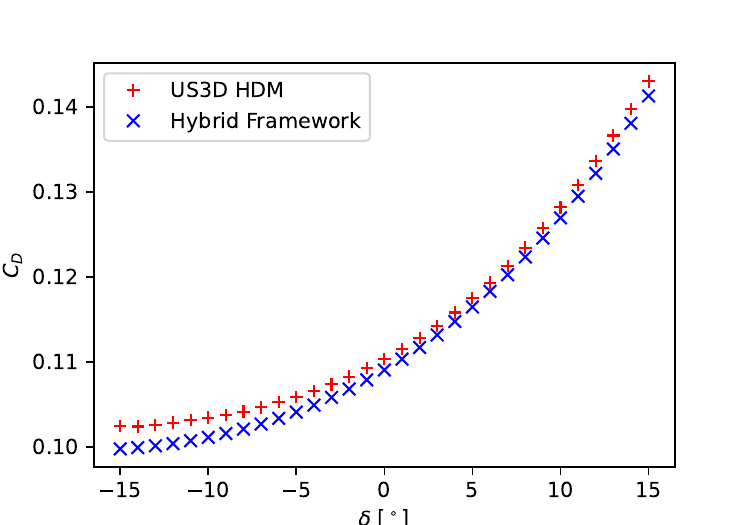}
\caption{Drag coefficient}
\end{subfigure}
\begin{subfigure}[t]{0.495\linewidth}
\includegraphics[width=1\textwidth]{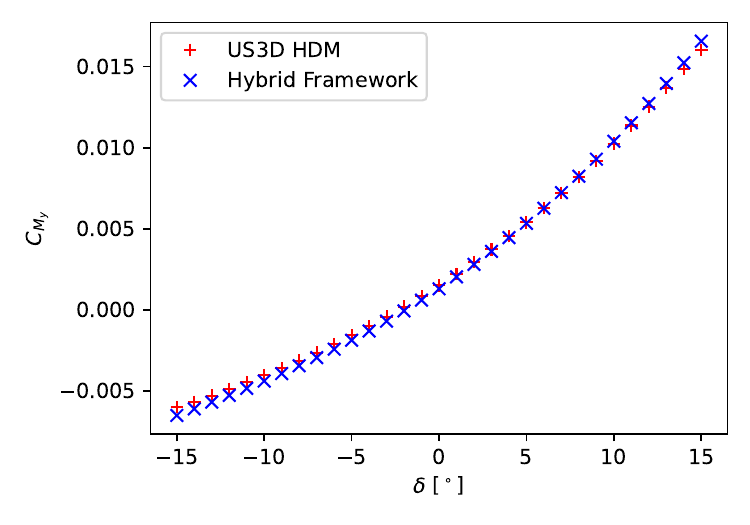}
\caption{Pitch moment coefficient}
\end{subfigure}
\caption{Comparison of aerodynamic coefficients $C_L$, $C_D$, and $C_{M_y}$ between the US3D HDM and the hybrid AERO-F PROM with deflection model ($h = 50\text{ km}$, $V = 2.5\text{ km/s}$, $\alpha = 16^\circ$).}
\label{fig-clcdcm}
\end{figure}

Fig.~\ref{fig-clcdcm} illustrates the lift, drag, and pitching moment coefficients obtained with the hybrid surrogate and compared 
directly against the US3D reference. The data correspond to the worst-case flight condition ($h = 50\text{ km}$, $V = 2.5\text{ km/s}$, $\alpha = 16^\circ$),
which exhibits the largest relative error bounds for both lift and pitching moment among the configurations 
considered.

The close agreement observed across the entire actuation sweep demonstrates that the additive superposition formulation can represent 
the resulting nonlinear aerodynamic response without a substantial loss of global fidelity. By combining the physics-derived baseline 
with data-driven operator corrections, the hybrid framework provides an effective treatment of geometric deformation that would 
otherwise complicate conventional PROM construction. The resulting surrogate reduces online evaluation costs relative to the full HDM while retaining the analytical structure utilized in 
subsequent flight control synthesis.

\subsection{Unified Polynomial Representation for Online Control Synthesis}
The development of the final analytical surrogate is dictated by the mathematical structure of the tracking controller. Specifically, 
the LTV-MPC scheme designed in Section~\ref{sec:LTV-MPCDesignforTracking:IGCofHGVs} linearizes the longitudinal dynamics about a 
reference trajectory at each sampling instant. 
The resulting LTV model matrices, which 
generalize the state and control Jacobians, are incorporated directly into the MPC optimization problem. Consequently, the aerodynamic
models must be available in explicit differentiable form to enable efficient evaluation of these matrices. Although the data-driven correction layer has an explicit analytical representation, the baseline component is a localized PROM. Because this PROM operates as 
an implicit numerical model that evaluates discrete flow fields rather than exposing analytical differentiable equations, the 
complete hybrid surrogate cannot be directly incorporated into the LTV-MPC linearization loop.

To resolve this structural mismatch, the input-output behavior of the complete hybrid surrogate, combining the localized PROM baseline
and additive deflection corrections, is compiled into a single unified multivariate polynomial regression. This representation 
provides a consistent analytical approximation over the operational parameter space while yielding smooth gradients for continuous 
evaluation of the LTV model matrices.

To construct this representation, the complete hybrid framework ($C_X$) is evaluated over a dense 
design of experiments comprising 2,200 test points 
uniformly distributed within the four-dimensional operational flight envelope. Least-squares polynomial fits matching the functional 
form in \eqref{eq:poly} are then regressed over these outputs using the same truncation degree sequence, $(m_h, m_V, m_\alpha, 
m_\delta) = (1, 1, 3, 3)$. This procedure yields the smooth, fully differentiable analytical approximations $C_{L}^{\mathrm{poly}}
(h,V,\alpha,\delta)$, $C_{D}^{\mathrm{poly}}(h,V,\alpha,\delta)$, and $C_{M_y}^{\mathrm{poly}}(h,V,\alpha,\delta)$. By reducing 
aerodynamic evaluation to a set of noniterative algebraic expressions, the resulting unified surrogate introduces negligible online 
computational overhead and is therefore suitable for 
deployment within the high-frequency loops of the onboard flight 
control computer. 

\section{Trajectory Tracking Framework Using LTV-MPC} 
\label{sec:LTV-MPCDesignforTracking:IGCofHGVs}
The trajectory tracking control design based on LTV-MPC is presented in this section. The tracking controller is a full-state feedback design that constrains the control-surface deflection magnitude.
In addition, the nonlinear constraints on dynamic pressure and stagnation heat rate are incorporated as conservative linear constraints on the flight speed.


The actuator model considered for the closed-loop control design may differ from that used in the trajectory optimization. It is given by
\begin{equation} 
	\label{eq:HGV_dynamics_actuator_control_generic} 
	\dot{\delta} = \mathcal{L}_2(\delta,u)
\end{equation}
where $\mathcal{L}_2$ is a linear operator. For example, $\mathcal{L}_2$ represents a first-order lag filter in our closed-loop simulations (cf. Eq.~\eqref{eq:HGV_dynamics_actuator}). For compactness, the longitudinal dynamics in 
Eqs.~\eqref{eq:HGV_dynamics_speed}--\eqref{eq:HGV_dynamics_pitch_rate}, together with the actuator dynamics in 
Eq.~\eqref{eq:HGV_dynamics_actuator_control_generic}, are written as
\begin{equation} 
	\label{eq:governing_nonlin_system} 
	\dot{\vec{x}} = \vec{f}(\vec{x},u)
\end{equation}
where $\vec{x}\in\mathbb{R}^5$ is the state vector, $u\in\mathbb{R}$ is the control input, and 
$\vec{f}:\mathbb{R}^5\times\mathbb{R}\rightarrow\mathbb{R}^5$ is the nonlinear function describing the longitudinal dynamics. 
Specifically,
\begin{equation*}
    \vec{x} =
    \begin{bmatrix}
        V \\ \alpha \\ \gamma \\ \dot{\theta} \\ \delta
    \end{bmatrix},
    \qquad
    \vec{f}(\vec{x},u) =
    \begin{bmatrix}
	    \displaystyle{\frac{D}{m_a} - g(h)\sin\gamma} \\[1ex]
	    \displaystyle{\dot{\theta} - \frac{L}{m_aV} + \frac{g(h)}{V}\cos\gamma - \frac{V\cos\gamma}{R_E+h}} \\[1ex]
	    \displaystyle{\frac{L}{m_aV} - \frac{g(h)}{V}\cos\gamma + \frac{V\cos\gamma}{R_E+h}}\\[1ex]
	    \displaystyle{\frac{M_y}{I_y}}\\ 
	    \mathcal{L}_2(\delta,u)
    \end{bmatrix}
\end{equation*}
The altitude $h$ is treated as a time-varying parameter within the LTV-MPC framework for closed-loop control synthesis. This variation, which is described by Eq. \eqref{eq:HGV_kinematics_altitude}, depends on the closed-loop flight speed and flight path angle profiles. 

The dynamic pressure and stagnation heat rate constraints in Eq.~\eqref{eq:path_constraints} are nonlinear. To incorporate these 
constraints into the LTV-MPC formulation, they are converted into linear constraints on the flight speed under the assumption that 
the vehicle altitude, and hence the atmospheric density, is known. The corresponding speed limits are defined as
\begin{equation} \label{eq:speed_limits_DP_SHR}
    V_{q_d}(h) := \sqrt{\frac{2q_{d_{\mathrm{max}}}}{\rho(h)}}, \qquad V_{q_s}(h) := \left(\frac{q_{s_{\mathrm{max}}}} 
	{C_s\sqrt{\rho(h)}} \right)^{1/3}
\end{equation}
At a given altitude $h$, the dynamic pressure and stagnation heat rate constraints in Eq.~\eqref{eq:path_constraints} are satisfied 
when $V\leq V_{\mathrm{max}}$
with $V_{\mathrm{max}}=V_{q_d}(h)$ and $V_{\mathrm{max}}=V_{q_s}(h)$, respectively. Thus, each nonlinear path constraint can be 
represented by an upper bound on the flight speed.

\subsection{Tracking Error Model}
The LTV-MPC formulation requires a linear model of the dynamics in Eq.~\eqref{eq:governing_nonlin_system} about a time-varying 
reference trajectory $\vec{x}_r(t)$ and reference control input $u_r(t)$ obtained from the trajectory optimization (see 
Section~\ref{sec:GuidanceSynthesis}). We assume that there exists a pair of time-varying matrices $(\vec{A}(t),\vec{B}(t))$ such that
\begin{equation} 
	\label{eq:linear_expansion} 
	\vec{f}\left(\vec{x}(t),u(t)\right) 
	= \vec{f}\left(\vec{x}_r(t),u_r(t)\right) + \vec{A}(t)\left(\vec{x}(t)-\vec{x}_r(t)\right) + 
	\vec{B}(t)\left(u(t)-u_r(t)\right) + \vec{\omega}(t)
\end{equation}
holds in a neighborhood of the reference trajectory $\left(\vec{x}_r(t),u_r(t)\right)$ over the entire mission, i.e., 
$t\in[t_0,t_f]$. Here,
\begin{equation*}
\begin{split}
\vec{\omega}(t)
&:= \vec{\omega}\left(\vec{x}(t),\vec{x}_r(t),u(t),u_r(t)\right) \\
&= \vec{f}\left(\vec{x}(t),u(t)\right)
-\left[
\vec{f}\left(\vec{x}_r(t),u_r(t)\right)
+\vec{A}(t)\left(\vec{x}(t)-\vec{x}_r(t)\right)
+\vec{B}(t)\left(u(t)-u_r(t)\right)
\right]
\end{split}
\end{equation*}
represents the linearization error and can be treated as a time-varying disturbance. The matrix pair $(\vec{A}(t),\vec{B}(t))$ thus 
generalizes the conventional Jacobian matrices evaluated along the reference trajectory. Define the state and control perturbations as
%
\begin{equation*}
    \Delta\vec{x}(t):=\vec{x}(t)-\vec{x}_r(t), \qquad \Delta u(t):=u(t)-u_r(t)
\end{equation*}
Then, Eq.~\eqref{eq:linear_expansion} yields the error dynamics
\begin{equation} \label{LTV system}
    \Delta\dot{\vec{x}} = \vec{A}(t)\Delta\vec{x} +\vec{B}(t)\Delta u +\vec{\omega}(t)
\end{equation}
Thus, Eq.~\eqref{LTV system} describes the HGV longitudinal dynamics in a neighborhood of the time-varying reference trajectory and 
control input. A discrete-time representation of this system is
\begin{equation} 
\label{eq:LTV_discrete_time}
    \Delta\vec{x}(k+1) = \vec{A}_d(k)\Delta\vec{x}(k) +\vec{B}_d(k)\Delta u(k) + \vec{\omega}(k)
\end{equation}
where $k\in\mathbb{Z}_{\geq 0}$ denotes the sampling time step.
In addition, $\vec{\omega}(k)$ is the discrete form of disturbance $\vec{\omega}(t)$ and matrices $\vec{A}_d(k)$ and $\vec{B}_d(k)$ are discretized versions of their continuous-time counterparts $\vec{A}(t)$ and $\vec{B}(t)$, respectively. Without loss of generality, it is assumed that $(\vec{A}_d(k), \vec{B}_d(k))$ is a stabilizable pair for all $k$ and the discretization time step is taken to 
be equal to the sampling interval in this work.

\subsection{LTV-MPC Formulation}
MPC is a finite-horizon optimal control strategy that predicts future system behavior using an available model of the system~\cite{rawlings2017model}. 
MPC has been widely used in connection with aerospace applications.
Most relevant to our work is the nonlinear MPC framework outlined in Ref. \cite{Ru} for trajectory-tracking in a quadrotor platform.
Here, we propose an LTV-MPC framework that yields a full-state feedback controller suitable for HGV trajectory tracking. The resulting controller respects the physical limits of control-surface deflection, and  constrains flight speed so as to satisfy limits on dynamic pressure and stagnation heat rate in closed-loop. These constraints are imposed in a manner that retains the recursive feasibility of the control synthesis problem, as will be described below.

In this work, the LTV system in Eq.~\eqref{eq:LTV_discrete_time} serves as the MPC prediction model. The disturbance $\vec{\omega}(k)$ is not explicitly modeled in the prediction equations. Although robust MPC approaches can account 
for such disturbances, they generally require additional numerical computations~\cite{kohler2024analysis}. Here, the objective is to 
obtain a simple yet effective MPC formulation without incurring significant computational cost. Accordingly, the disturbance is set 
to zero in the prediction model.

Furthermore, the model matrices---along with the reference state and control input---are held fixed over each prediction horizon. The resulting prediction model is therefore linear time 
invariant over each horizon, which reduces the computational complexity of the MPC optimization problem~\cite{falcone2007, 
falcone2008linear}. This approximation is further justified by selecting sufficiently small sampling intervals and a finite number of 
prediction steps, resulting in a short prediction horizon over which the underlying system evolves only moderately.

The prediction and control horizons are taken to be equal and consist of $N$ sampling time steps. At time step $k$, the prediction 
equations are obtained from Eq.~\eqref{eq:LTV_discrete_time} by setting $\vec{\omega}(k)=\vec{0}$ and holding the model matrices 
$(\vec{A}_d(k),\vec{B}_d(k))$ as well as the reference state-control input pair fixed at their respective values at time step $k$. 
Thus, the prediction equations can then be written in compact form as
\begin{equation} 
	\label{predictionequations} 
	\Delta\vec{X}(k) = \vec{F}(k)\Delta\vec{x}(k) + \vec{H}(k)\Delta\vec{U}(k)
\end{equation} 
where
\begin{eqnarray*}
& \Delta \vec{X}(k) = \begin{bmatrix} \Delta\vec{x}(k+1) \\ \Delta\vec{x}(k+2) \\ \vdots \\ \Delta\vec{x}(k+N) \end{bmatrix},
\qquad \Delta\vec{U}(k) = \begin{bmatrix} \Delta u(k) \\ \Delta u(k+1) \\ \vdots \\ \Delta u(k+N-1) \end{bmatrix}, 
\qquad \vec{F}(k) = \begin{bmatrix} \vec{A}_d(k) \\ \vec{A}_d^2(k) \\ \vdots \\ \vec{A}_d^N(k) \end{bmatrix} \\
& \vec{H}(k) = \begin{bmatrix} \vec{B}_d(k) & \cdot & \cdot & \cdot & \cdot & \vec{O} \\ 
\vec{A}_d(k)\vec{B}_d(k) & \vec{B}_d(k) & \cdot & \cdot & \cdot & \vec{O} \\
\vec{A}_d^2(k)\vec{B}_d(k) & \vec{A}_d(k)\vec{B}_d(k) & \vec{B}_d(k) & \cdot & \cdot & \vec{O} \\
\cdot & \cdot & \cdot & \cdot & \cdot & \cdot \\
\cdot & \cdot & \cdot & \cdot & \cdot & \cdot \\
\vec{A}_d^{N-1}(k)\vec{B}_d(k) & \vec{A}_d^{N-2}(k)\vec{B}_d(k) & \cdot & \cdot & \vec{A}_d(k)\vec{B}_d(k) & \vec{B}_d(k)
\end{bmatrix}
\end{eqnarray*}

MPC determines the control action by minimizing a user-defined cost function after each sampling interval. The cost function is 
selected to balance control objectives, such as reference tracking or regulation, against control effort. Here, the control objective 
is to regulate the state perturbations by driving the predicted perturbations in Eq.~\eqref{predictionequations} toward the 
origin, $\Delta\vec{X}(k)\rightarrow\vec{0}$. Accordingly, the cost function penalizes quadratic deviations of the predicted state 
and control input from their reference values, together with a terminal state perturbation. The resulting quadratic cost function is
\begin{equation}
\label{eq:cost_function_1}
\begin{split}
J\left(\Delta\vec{x}(k),\Delta\vec{U}(k)\right) &=
\Delta\vec{x}^{\text{T}}(k+N)\vec{P}_f(k)\Delta\vec{x}(k+N) \\
&\quad+ \sum_{i=1}^{N-1} \Delta\vec{x}^{\text{T}}(k+i)\vec{P}(k)\Delta\vec{x}(k+i)
+ \sum_{i=0}^{N-1}r(k)\Delta u^2(k+i) \\
&= \Delta\vec{X}^{\text{T}}(k)\vec{\overline{P}}_N(k)\Delta\vec{X}(k)
+ \Delta\vec{U}^{\text{T}}(k)\vec{\overline{R}}_N(k)\Delta\vec{U}(k)
\end{split}
\end{equation}
where $\vec{P}_f(k)\in\mathbb{R}^{5\times5}$ is a positive definite terminal-state weighting matrix,
$\vec{P}(k)\in\mathbb{R}^{5\times5}$ is a positive definite state-weighting matrix, and $r(k)>0$ is the control-input weight. The corresponding lifted weighting matrices are
\begin{equation*}
\vec{\overline{P}}_N(k) =
\mathrm{diag}\left( \vec{P}(k),\dots,\vec{P}(k),\vec{P}_f(k) \right)
= \mathrm{diag}\left(\vec{I}_{N-1}\otimes\vec{P}(k),\vec{P}_f(k)\right),
\qquad
\vec{\overline{R}}_N(k) = \vec{I}_N\otimes r(k)
\end{equation*}
The terminal weighting matrix $\vec{P}_f(k)$ is selected as the stabilizing solution of the discrete-time algebraic Riccati equation 
\begin{equation*}
\begin{split}
\vec{P}_f(k)={}&
\vec{A}_d^{\text{T}}(k)\vec{P}_f(k)\vec{A}_d(k)
-\vec{A}_d^{\text{T}}(k)\vec{P}_f(k)\vec{B}_d(k) \\
&\quad\times
\left(r(k)+\vec{B}_d^{\text{T}}(k)\vec{P}_f(k)\vec{B}_d(k)\right)^{-1}
\vec{B}_d^{\text{T}}(k)\vec{P}_f(k)\vec{A}_d(k)
+\vec{P}(k)
\end{split}
\end{equation*}
which admits a unique positive definite solution at each $k \in \mathbb{Z}_{\geq 0}$ as $(\vec{A}_d(k), \vec{B}_d(k))$ is a stabilizable pair, $\vec{P}(k)$ is positive definite and $r(k) > 0$ \cite[Chapter 2]{lewis2012optimal}.
Substitution of Eq.~\eqref{predictionequations} into Eq.~\eqref{eq:cost_function_1} yields the quadratic function of 
$(\Delta\vec{x}(k), \Delta\vec{U}(k))$
\begin{equation} 
\label{eq:cost_function_quadratic_form}
\begin{split}
J(\Delta\vec{x}(k),\Delta\vec{U}(k)) ={}& 
\Delta\vec{U}^{\text{T}}(k) \left[ \vec{H}^{\text{T}}(k)\vec{\overline{P}}_N(k)\vec{H}(k) +
	\vec{\overline{R}}_N(k) \right] \Delta\vec{U}(k) \\
&+ 2\left(\vec{F}(k)\Delta\vec{x}(k)\right)^{\text{T}} 
\vec{\overline{P}}_N(k)\vec{H}(k)\Delta\vec{U}(k) \\
&+ \left(\vec{F}(k)\Delta\vec{x}(k)\right)^{\text{T}} 
\vec{\overline{P}}_N(k) \left(\vec{F}(k)\Delta\vec{x}(k)\right)
\end{split}
\end{equation}
The control-input constraints are specified as
\begin{equation} 
\label{eq:control_magnitude_constraints}
\vec{1}_N\otimes\Delta u_{\mathrm{min}}(k) \leq \Delta\vec{U}(k) \leq \vec{1}_N\otimes\Delta u_{\mathrm{max}}(k)
\end{equation}
where
\begin{equation*}
\Delta u_{\mathrm{min}}(k)=u_{\mathrm{min}}-u_r(k), \qquad \Delta u_{\mathrm{max}}(k)=u_{\mathrm{max}}-u_r(k)
\end{equation*}
with $u_r(k)$ denoting the reference control input at time step $k$, and $u_{\mathrm{min}}$ and $u_{\mathrm{max}}$ denoting the 
minimum and maximum allowable control inputs, respectively.

State constraints are imposed on the deflection angle and flight speed. The deflection angle is constrained throughout the MPC 
prediction horizon, whereas the speed constraint is imposed only on the terminal state. Specifically,
\begin{align*}
    \vec{G}_V\left(\vec{x}_r(k)+\Delta\vec{x}(k+N)\right) &\leq V_{\mathrm{max}}(k) \\
    \vec{G}_\delta\left(\vec{x}_r(k)+\Delta\vec{x}(k+i)\right) &\leq \delta_{\mathrm{max}}, \quad i=1,2,\ldots,N\\
    \vec{G}_\delta\left(\vec{x}_r(k)+\Delta\vec{x}(k+i)\right) &\geq\delta_{\mathrm{min}}, \quad i=1,2,\ldots,N
\end{align*}
where
\begin{equation*}
\vec{G}_V= \begin{bmatrix} 1 & 0 & 0 & 0 & 0 \end{bmatrix}, \qquad 
\vec{G}_\delta= \begin{bmatrix} 0 & 0 & 0 & 0 & 1 \end{bmatrix}
\end{equation*}
Furthermore, $\delta_{\mathrm{max}}$ and $\delta_{\mathrm{min}}$ are respectively the maximum and minimum values of the deflection angle $\delta$, and $V_{\mathrm{max}} (k)$, which is specified based on the speed limits in Eq. \eqref{eq:speed_limits_DP_SHR}, corresponds to the altitude $h(k)$. None of these bounds vary over the prediction horizon.
The hard state constraints above can render the optimization problem infeasible. To avoid this possibility and promote recursive 
feasibility, non-negative slack variables are introduced and the state constraints are reformulated as soft constraints:
\begin{align*}
    \vec{G}_V\left(\vec{x}_r(k)+\Delta\vec{x}(k+N)\right)-\sigma_V &\leq V_{\mathrm{max}} (k) \\ 
    \vec{G}_\delta\left(\vec{x}_r(k)+\Delta\vec{x}(k+i)\right) -\sigma_{\delta_1}(i) &\leq\delta_{\mathrm{max}}, \quad i=1,2,\ldots,N  \\
    \vec{G}_\delta\left(\vec{x}_r(k)+\Delta\vec{x}(k+i)\right) +\sigma_{\delta_2}(i) &\geq\delta_{\mathrm{min}}, \quad i=1,2,\ldots,N
\end{align*}
where $\sigma_{(\cdot)}$ are non-negative slack variables. Define
\begin{equation*}
\vec{\sigma}_{\delta_j} := \begin{bmatrix} \sigma_{\delta_j}(1) & \sigma_{\delta_j}(2) & \cdots & \sigma_{\delta_j}(N) 
\end{bmatrix}^{\text{T}}, \qquad j=1,2.
\end{equation*}
The terminal state perturbation can be written as
\begin{equation} \label{eq:MPC_terminal_state}
\Delta\vec{x}(k+N) = \vec{A}_d^N(k)\Delta\vec{x}(k) + \vec{\overline{B}}_d(k)\Delta\vec{U}(k)
\end{equation}
where
\begin{equation*}
\vec{\overline{B}}_d(k) = \begin{bmatrix} \vec{A}_d^{N-1}(k)\vec{B}_d(k) & \vec{A}_d^{N-2}(k)\vec{B}_d(k) & \cdot & \cdot & \cdot &
\vec{A}_d(k)\vec{B}_d(k) & \vec{B}_d(k) \end{bmatrix}.
\end{equation*}
Using the expression of $\Delta\vec{x}(k+N)$ in Eq. \eqref{eq:MPC_terminal_state} and the predicted perturbations in Eq.~\eqref{predictionequations}, the soft state constraints can be equivalently written as
\begin{align}
    \vec{G}_V\vec{\overline{B}}_d(k)\Delta\vec{U}(k)-\sigma_V &\leq \left(V_{\mathrm{max}}(k) -\vec{G}_V\vec{x}_r(k)\right) 
	-\vec{G}_V\vec{A}_d^N(k)\Delta\vec{x}(k) 
	\label{eq:state_constraint_speed_matrix_form} \\
    \vec{\overline{G}}_\delta\vec{H}(k)\Delta\vec{U}(k)-\vec{\sigma}_{\delta_1} &\leq
    \left(\delta_{\mathrm{max}}-\vec{G}_\delta\vec{x}_r(k)\right)\vec{1}_N
    -\vec{\overline{G}}_\delta\vec{F}(k)\Delta\vec{x}(k)
    \label{eq:state_constraint_deflection_1_matrix_form} \\
    \vec{\overline{G}}_\delta\vec{H}(k)\Delta\vec{U}(k)+\vec{\sigma}_{\delta_2}
    &\geq
    \left(\delta_{\mathrm{min}}-\vec{G}_\delta\vec{x}_r(k)\right)\vec{1}_N
    -\vec{\overline{G}}_\delta\vec{F}(k)\Delta\vec{x}(k)
    \label{eq:state_constraint_deflection_2_matrix_form}
\end{align}
where $\vec{\overline{G}}_\delta=\vec{I}_N\otimes\vec{G}_\delta$.

The LTV-MPC optimization problem at each time step $k\in\mathbb{Z}_{\geq0}$ is therefore given by
\begin{align} 
    \min_{\Delta\vec{U}(k),\,\sigma_V\geq0,\,\vec{\sigma}_{\delta_1}\geq0,\,\vec{\sigma}_{\delta_2}\geq0}
    &\quad
    J\left(\Delta\vec{x}(k),\Delta\vec{U}(k)\right)
    +s_V\sigma_V^2
    +s_{\delta_1}\|\vec{\sigma}_{\delta_1}\|^2
    +s_{\delta_2}\|\vec{\sigma}_{\delta_2}\|^2
    \notag \\
    \text{subject to}
    &\quad
    \eqref{eq:control_magnitude_constraints},
    \eqref{eq:state_constraint_speed_matrix_form},
    \eqref{eq:state_constraint_deflection_1_matrix_form},
    \eqref{eq:state_constraint_deflection_2_matrix_form} 
\label{eq:MPC-QP}
\end{align}
where $J\left(\Delta\vec{x}(k),\Delta\vec{U}(k)\right)$ is given by Eq.~\eqref{eq:cost_function_quadratic_form}, and $s_V>0$ and $s_{\delta_i}>0$, $i=1,2$, are the weights associated with the slack variables.
It is worth noting that a finite slack weight would permit violation of the (hard) constraint. As a slack weight diminishes, a large value of the associated slack variable can be accommodated with only minimal changes to the cost function value. Conversely, setting an infinitely large slack weight is equivalent to imposing the hard constraint. 

The following theorem establishes a useful property of the LTV-MPC optimization problem.
\begin{theorem}
The optimization problem in Eq.~\eqref{eq:MPC-QP} is a strictly convex quadratic program (SCQP).
\end{theorem}

\begin{proof}
Define
\begin{equation*}
\begin{split}
\overline{J}\big(\Delta\vec{x}(k),\Delta\vec{U}(k),\sigma_V, \vec{\sigma}_{\delta_1},\vec{\sigma}_{\delta_2} \big)
:={}& J\left(\Delta\vec{x}(k),\Delta\vec{U}(k)\right) +s_V\sigma_V^2 \\
&+ s_{\delta_1}\|\vec{\sigma}_{\delta_1}\|^2 +s_{\delta_2}\|\vec{\sigma}_{\delta_2}\|^2
\end{split}
\end{equation*}
and define the optimization variable vector as
\begin{equation*}
\vec{\zeta}(k) := \begin{bmatrix} \Delta\vec{U}^{\text{T}}(k) & \sigma_V & \vec{\sigma}_{\delta_1}^{\text{T}} & 
\vec{\sigma}_{\delta_2}^{\text{T}} \end{bmatrix}^{\text{T}}
\end{equation*}
The cost function is strictly convex in $\vec{\zeta}(k)$ because its Hessian is positive definite:
\begin{equation*}
\frac{\partial^2\overline{J}}{\partial\vec{\zeta}^2(k)}
=
2\,\mathrm{diag}\left(
\vec{H}^{\text{T}}(k)\vec{\overline{P}}_N(k)\vec{H}(k)
+\vec{\overline{R}}_N(k),\,
s_V,\,
s_{\delta_1}\vec{I}_N,\,
s_{\delta_2}\vec{I}_N
\right)>0
\end{equation*}
Indeed, $\vec{H}^{\text{T}}(k)\vec{\overline{P}}_N(k)\vec{H}(k)$ is positive semidefinite, while 
$\vec{\overline{R}}_N(k)>0$, $s_V>0$, and $s_{\delta_i}>0$, $i=1,2$, by construction. Moreover, all constraints are affine in the 
optimization variables and therefore define a convex feasible set. Hence, Eq.~\eqref{eq:MPC-QP} is an SCQP.
\end{proof}

As an SCQP, the optimization problem in Eq.~\eqref{eq:MPC-QP} admits a unique global minimizer~\cite{Boyd_Vandenberghe_2004} and can 
be solved efficiently using standard quadratic programming solvers. Let $\vec{\zeta}^{\star}(k)$ denote the solution at time step $k$.
The corresponding optimal control perturbation sequence is
\begin{equation*}
\Delta\vec{U}^{\star}(k) = \begin{bmatrix} \Delta u^{\star}(k) & \Delta u^{\star}(k+1) & \Delta u^{\star}(k+2) & \dots & 
\Delta u^{\star}(k+N-1) \end{bmatrix}^{\text{T}}
\end{equation*}
Only the first control action is applied, with the commanded control input given by
\begin{equation*}
u(k)=u_r(k)+\Delta u^{\star}(k).
\end{equation*}
The optimization is then repeated at the next sampling time using the updated state measurement and reference trajectory.

\subsection{Closed-loop Implementation}
Assume that $t \in [t_0,t_f]$ ($t_0=0$ without loss of generality) denotes the time window of the re-entry mission obtained from the 
trajectory optimization. Let $n_d$ denote the number of collocation points in the trajectory solution, and let
$\left\{(\chi_d,h_d,\vec{x}_d,u_d)^{(j)}\right\}$, $j=1,2,\dots,n_d$, denote the optimized trajectory data. Let $\Delta t$ denote the 
sampling interval (or discretization time step) of the LTV-MPC controller, and discretize the mission time window into time instances 
separated by $\Delta t$. At the $k$-th time step,
\begin{equation*}
    t_k=t_0+k\Delta t
\end{equation*}
The optimized trajectory data are interpolated to obtain the reference trajectory-control pair $(\vec{x}_r(t_k),u_r(t_k))$. Then, these reference quantities, along with the closed-loop altitude $h(t_k)$, are used to compute the continuous-time LTV model matrices $\vec{A}(t_k)$ and $\vec{B}(t_k)$, from which the corresponding discrete-time matrices are obtained using a suitable discretization method, such as Euler discretization. The resulting discrete-time model and reference pair are then used to solve the SCQP in Eq.~\eqref{eq:MPC-QP} and compute the control input
$u(k)$, or equivalently $u(t_k)$. This procedure is repeated at every $\Delta t$ over the entire mission. A summary of the proposed trajectory tracking framework is provided in Algorithm~\ref{alg:LTV-MPC-2}. 

One of the key features of the slack-variable approach is that it prioritizes the minimization of constraint violations over trajectory tracking when the corresponding constraint becomes active. 
Consequently, trajectory tracking performance may deteriorate, at least temporarily, under such conditions. The parameters of the LTV-MPC optimization problem in Eq. \eqref{eq:MPC-QP} must be selected carefully to balance tracking performance and constraint satisfaction.
To this end, most important are the slack-variable weights $s_V$ and $s_{\delta_{i}}, i=1,2$. In this work, $s_{\delta_{i}}$ are considered constant parameters and $s_V$ is chosen adaptively, as described in Algorithm~\ref{alg:LTV-MPC-2}.
%
While a finite $s_V$ permits violation of the (hard) constraint, a large $s_V$ makes such violation increasingly costly. Thus, the value of $s_V$ is ramped up once the speed constraint becomes active. 
Notably, the fractions $\phi_i \in (0,1)$ are introduced to activate the speed constraint 
sufficiently early while effectively tightening the constraint thresholds.
Additionally, the speed-perturbation weight $p_V$ is updated to avoid large speed tracking errors while the speed constraint is active.

\begin{algorithm}[!h]
\caption{HGV Closed-loop Trajectory Tracking Framework}
\label{alg:LTV-MPC-2}
\textbf{Initialization:} Given an optimized trajectory with a mission time window $t\in[t_0,t_f]$, select a sampling interval 
$\Delta t$, and set $t_k=t_0$ and $k=0$. \\

\textbf{LTV-MPC parameters:} Choose the parameters $\vec{P} = \text{diag}\left( p_V, p_\alpha, p_\gamma, p_{\dot{\theta}}, p_\delta \right) > 0$, $r>0$, $N$, $\delta_{\mathrm{min}}$, and $\delta_{\mathrm{max}}$. Set the slack-variable 
parameters $s_{\delta_i}$, $i\in\{1,2\}$, and $\phi_i\in(0,1)$, $i\in\{d,s,V_1,V_2,V_3\}$. \\

\While{\(t_k < t_f\)}{
Interpolate to obtain $(\vec{x}_r(t_k),u_r(t_k))$ and compute the continuous-time LTV model matrices $\vec{A}(t_k)$ and $\vec{B}(t_k)$.
\\

Compute $\vec{A}_d(k)$ and $\vec{B}_d(k)$ from $\vec{A}(t_k)$ and $\vec{B}(t_k)$. Set $\Delta\vec{x}(k)=\vec{x}(t_k)-\vec{x}_r(t_k)$, $\vec{P}(k) = \vec{P}$ and $r(k) = r$.
\\

\uIf{$q_d(t_k)\geq\phi_d q_{d_{\mathrm{max}}}$~\textnormal{and}~$q_s(t_k)\geq\phi_s q_{s_{\mathrm{max}}}$}{Set $V_{\mathrm{max}}=
\phi_{V_1}\min\left\{V_{q_d}(h(t_k)),V_{q_s}(h(t_k))\right\}$. Specify $s_V=s_{V_1}\gg0$, and update $p_V = p_{V_1}>0$.} 
\uElseIf{$q_d(t_k)\geq\phi_d q_{d_{\mathrm{max}}}$}{Set $V_{\mathrm{max}}=\phi_{V_2}V_{q_d}(h(t_k))$. Specify $s_V=s_{V_2}\gg0$ and 
update $p_V=p_{V_2}>0$.}
\uElseIf{$q_s(t_k)\geq\phi_s q_{s_{\mathrm{max}}}$}{Set $V_{\mathrm{max}}=\phi_{V_3}V_{q_s}(h(t_k))$. Specify $s_V=s_{V_3}\gg0$ and 
update $p_V=p_{V_3}>0$.}
\Else{Set an arbitrary $V_{\mathrm{max}}$ and a small $s_V>0$ (e.g., $10^{-6}$).}

Solve the SCQP in Eq.~\eqref{eq:MPC-QP} to compute $\Delta u^\star(k)$. Set $u(t_k)=u_r(t_k)+\Delta u^\star(k)$. \\


Integrate the HGV equations of motion \eqref{eq:HGV_kinematics_downrange}-\eqref{eq:HGV_dynamics_pitch_rate} and $\dot{\delta} = \mathcal{L}_2(\delta,u)$ from $t_k$ to $t_k+\Delta t$ using $u = u(t_k)$. \\

Set $t_k=t_k+\Delta t$ and $k=k+1$.
}
\end{algorithm}

\section{Numerical Simulations and Results}
\label{sec:NumericalResults}
This section presents the numerical simulations used to demonstrate the proposed framework. All simulations use a \textit{single optimized trajectory} generated by the trajectory optimizer. 
The optimized trajectory and its associated 
open-loop response are first analyzed in Section~\ref{sec:Open-loopresults}. The closed-loop tracking performance is then 
evaluated in Section~\ref{sec:Closed-loopresults} under two conditions: (a) nominal conditions, without parametric uncertainties 
or initial perturbations from the optimized trajectory, and (b) uncertain conditions, with uniformly distributed perturbations 
in the atmospheric density and aerodynamic coefficients, together with random initial perturbations. All simulations are 
performed using MATLAB \texttt{R2025b}, with \texttt{quadprog} used to solve the SCQP in Eq.~\eqref{eq:MPC-QP}.

\subsection{Optimal Trajectory Analysis and Open-Loop Performance}
\label{sec:Open-loopresults}
We first compute a representative HGV re-entry trajectory using the optimization framework described in 
Section~\ref{sec:GuidanceSynthesis}. As discussed previously, the optimized trajectory consists of a set of discrete points on a 
coarse temporal grid, which is subsequently analyzed in open-loop.

The trajectory optimization problem~\eqref{eq:trajectory_optimization} is solved using the analytical approximations 
$C_L^{\mathrm{poly}}(h,v,\alpha,\delta)$, $C_D^{\mathrm{poly}}(h,v,\alpha,\delta)$, and $C_{M_y}^{\mathrm{poly}}(h,v,\alpha,\delta)$ 
obtained from the hybrid modeling approach described in Section~\ref{sec:Reduced-OrderModelingofAerodynamicForcesandMoments}. 
For the constraints in~\eqref{eq:trajectory_optimization}, we specify
\begin{align}
    \alpha_{\mathrm{min}} &= -5^\circ, \qquad
    \alpha_{\mathrm{max}} = 25^\circ, \qquad
    \delta_{\mathrm{min}} = -15^\circ, \qquad
    \delta_{\mathrm{max}} = 15^\circ, \qquad
    t_{\mathrm{min}} = 1,000~\text{s}, \qquad
    t_{\mathrm{max}} = 3,000~\text{s}, \notag \\
    h_{\mathrm{min}} &= 20~\text{km}, \qquad
    h_{\mathrm{max}} = 21~\text{km}, \qquad
    q_{d_{\mathrm{max}}} = 40~\text{kPa}, \qquad
    q_{s_{\mathrm{max}}} = 6.5~\text{MW/m}^2 
\label{eq:trajectory_constraints}
\end{align}
Moreover, the actuator model in~\eqref{eq:trajectory_optimization} is chosen as
\begin{equation} \label{eq:HGV_trajectory_actuator}
    \dot{\delta}=u.
\end{equation}
The initial conditions are
\begin{equation}
    \chi(0)=0,\quad h(0)=80~\text{km},\quad V(0)=5~\text{km/s},\quad \gamma(0)=-5^\circ,\quad \alpha(0)=11^\circ,\quad
    \dot{\theta}(0)=0,\quad \delta(0)=-5^\circ 
\end{equation}

\begin{figure}[!hbt]
\centering
\begin{subfigure}[t]{0.495\linewidth}
\includegraphics[width=1\textwidth]{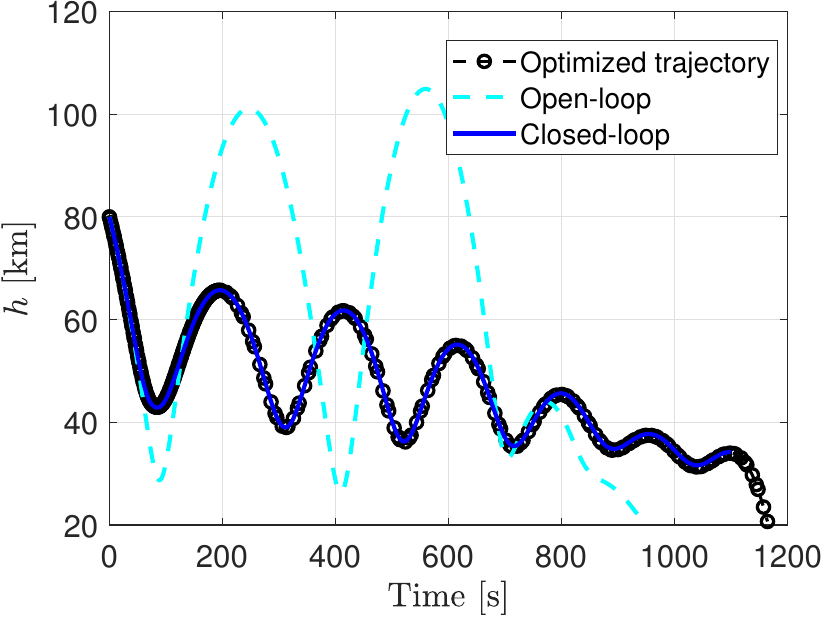}
\caption{Altitude}
\label{fig:Altitude_OptTrajectory_OL_nominalCL}
\end{subfigure}
\begin{subfigure}[t]{0.495\linewidth}
\includegraphics[width=1\textwidth]{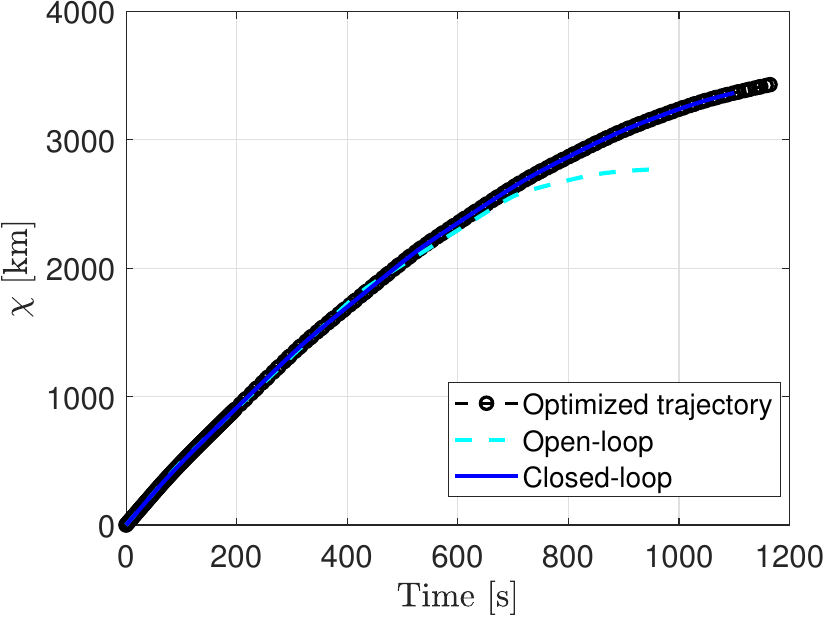}
\caption{Downrange}
\label{fig:Downrange_OptTrajectory_OL_nominalCL}
\end{subfigure}
\begin{subfigure}[t]{0.495\linewidth}
\includegraphics[width=1\textwidth]{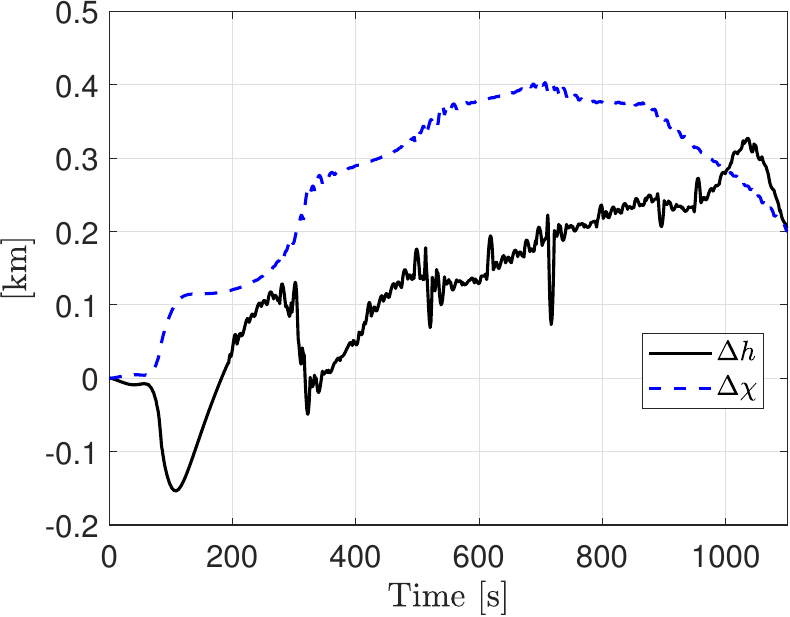}
\caption{Nominal closed-loop deviations in altitude and downrange}
\label{fig:Closed_loop_Nominal_altitude_downrange_error}
\end{subfigure}
\caption{Optimized, open-loop, and nominal closed-loop altitude and downrange, with closed-loop deviations in (c).}
\label{fig:trajectory_inertial_coordinates}
\end{figure}

The optimized trajectory contains $n_d=295$ collocation points, with $t_0=0$ and a final time of $t_f=1,164.57~\text{s}$. It reaches a 
maximum downrange of 3,429.65 km, with a final altitude of 20.7 km (see Figs.~\ref{fig:Altitude_OptTrajectory_OL_nominalCL} 
and~\ref{fig:Downrange_OptTrajectory_OL_nominalCL}). 
As shown in Fig.~\ref{fig:Altitude_OptTrajectory_OL_nominalCL}, this trajectory is oscillatory since no `quasi-equilibrium glide condition' \cite{liu2016entry} is enforced within the trajectory optimizer. Future work will investigate this aspect more closely. 

For the open-loop analysis, the equations of motion in Eqs.~\eqref{eq:HGV_kinematics_downrange}--\eqref{eq:HGV_dynamics_pitch_rate} 
are time-integrated on a refined temporal grid with a sampling interval of $\Delta t=0.01~\text{s}$. The optimized trajectory data 
point at $t=0$ is used as the initial condition. The deflection angle is treated as the control variable, and the actuator model used 
in the trajectory computation is therefore ignored for the open-loop analysis. This requires interpolation of the deflection-angle 
data contained in the optimized trajectory. We use a piecewise cubic Hermite polynomial interpolant implemented through MATLAB's 
\texttt{pchip} scheme. The resulting interpolated profile is referred to here as the ``open-loop'' deflection-angle profile. Note that 
this interpolant differs from the collocation basis used to compute the trajectory. Consequently, the interpolated open-loop 
deflection values generally differ from those obtained from the collocation basis between the trajectory data points.

The open-loop inertial-coordinate profiles are shown in Figs.~\ref{fig:Altitude_OptTrajectory_OL_nominalCL} 
and~\ref{fig:Downrange_OptTrajectory_OL_nominalCL}. The open-loop simulation is terminated at approximately $t=950~\text{s}$ to keep 
the final altitude slightly above 20 km, which is the lower limit specified for the trajectory computation 
(see~Eq.~\eqref{eq:trajectory_constraints}).

As shown in Figs.~\ref{fig:Altitude_OptTrajectory_OL_nominalCL} and~\ref{fig:Downrange_OptTrajectory_OL_nominalCL}, the inertial 
coordinates of the open-loop trajectory deviate significantly from those of the optimized trajectory. Because there are no 
initialization errors or parametric uncertainties, this deviation is primarily attributed to the discrepancy introduced by 
interpolating the optimized deflection-angle data. This interpretation is further supported by the fact that other interpolation 
schemes available in MATLAB, including linear, cubic polynomial, and spline interpolation, produce qualitatively similar open-loop 
responses. Hence, the optimized trajectory cannot be accurately reproduced using the open-loop deflection profile, demonstrating the 
need for closed-loop feedback, particularly in the presence of initialization errors and other sources of uncertainty.

\subsection{Closed-Loop Tracking Performance Evaluation}
\label{sec:Closed-loopresults}
For the closed-loop control simulations, the actuator dynamics (cf. Eq.~\eqref{eq:HGV_dynamics_actuator_control_generic}) are modeled as a first-order lag filter
\begin{equation}
    \dot{\delta}=-\frac{1}{\tau_a}\delta+\frac{1}{\tau_a}u
    \label{eq:HGV_dynamics_actuator}
\end{equation}
where $\tau_a>0$ denotes the actuator time constant and $u$ is the commanded deflection angle. The actuator dynamics in 
Eq.~\eqref{eq:HGV_dynamics_actuator} is different from the one in Eq.~\eqref{eq:HGV_trajectory_actuator}. The latter has been used in computing the optimized trajectory in Section~\ref{sec:Open-loopresults}. Due to this modeling discrepancy, the reference control input is set to $u_r(t)=0$ for all $t$ and for all the closed-loop tracking cases considered in this section. 

For all closed-loop simulations using Algorithm~\ref{alg:LTV-MPC-2}, MATLAB's \texttt{pchip} scheme is used for trajectory 
interpolation, and numerically computed Jacobian matrices are used as the LTV model matrices $\vec{A}(t)$ and $\vec{B}(t)$. The analytical approximations 
$C_L^{\mathrm{poly}}(h,v,\alpha,\delta)$, $C_D^{\mathrm{poly}}(h,v,\alpha,\delta)$, and $C_{M_y}^{\mathrm{poly}}(h,v,\alpha,\delta)$ are used in these computations. The \texttt{c2d} procedure in MATLAB is used to compute the discretized matrix pair $(\vec{A}_d(k), \vec{B}_d(k))$. 

We specify $q_{d_{\mathrm{max}}}=45~\text{kPa}$ and $q_{s_{\mathrm{max}}}=7~\text{MW/m}^2$. These thresholds are increased relative to
those used in the trajectory optimization to provide margins for closed-loop effects, including tracking errors, uncertainty, and 
modeling mismatch. The remaining LTV-MPC parameters are
\begin{align*}
    &\Delta t=0.01~\text{s}, \qquad
    N=10, \qquad
    \vec{P} =\mathrm{diag}\left(10^{-2},10^2,10^3,10^4,10^2\right), \qquad
    r=10^{-3} \\
    &\delta_{\mathrm{min}}=-14^\circ, \qquad
    \delta_{\mathrm{max}}=14^\circ, \qquad
    s_{\delta_1}=10^7, \qquad
    s_{\delta_2}=10^8
\end{align*}

The same sampling interval $\Delta t$ is used for the open-loop analysis in Section~\ref{sec:Open-loopresults}. The deflection-angle 
constraints are tightened by one degree relative to the corresponding physical limits used in the trajectory computation, as specified
in Eq.~\eqref{eq:trajectory_constraints}. This constraint tightening provides a buffer against physical constraint violations arising 
from the soft-constraint formulation. Finally, all closed-loop simulations are terminated at $t=1,100~\text{s}$ to exclude the terminal
dive phase of the HGV.

\begin{figure}[!hbt]
\centering
\begin{subfigure}[t]{0.4\linewidth}
\includegraphics[width=1\textwidth]{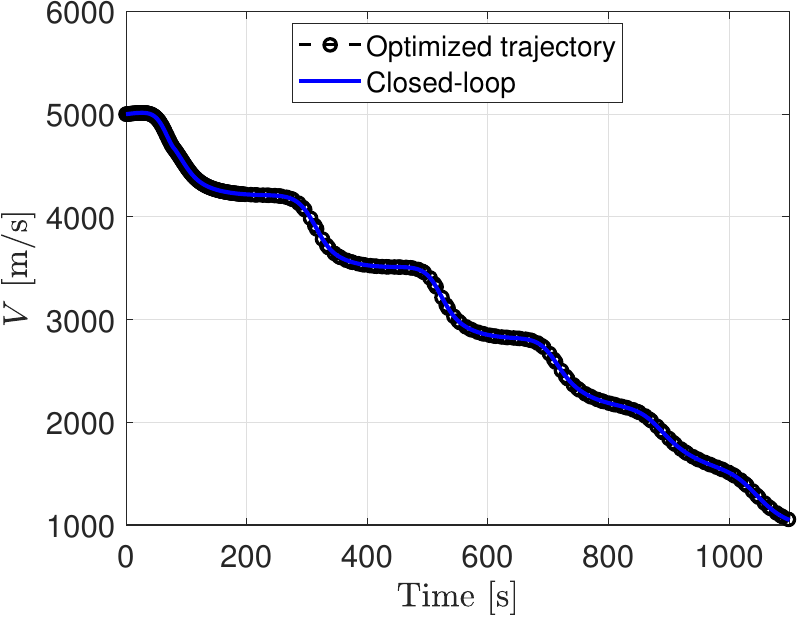}
\caption{Flight speed}
\label{fig:CL_Nominal_flight_speed}
\end{subfigure}
\begin{subfigure}[t]{0.4\linewidth}
\includegraphics[width=1\textwidth]{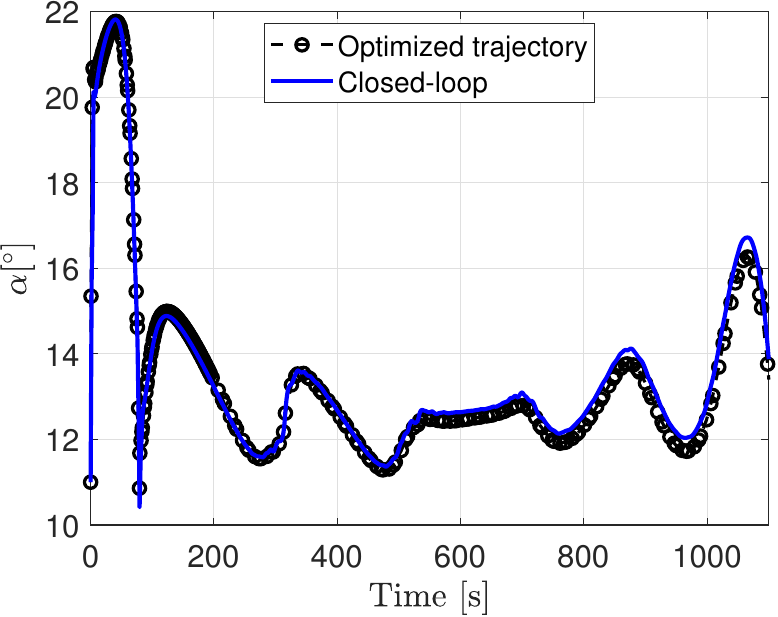}
\caption{Angle of attack}
\label{fig:CL_Nominal_AoA}
\end{subfigure}
\begin{subfigure}[t]{0.4\linewidth}
\includegraphics[width=1\textwidth]{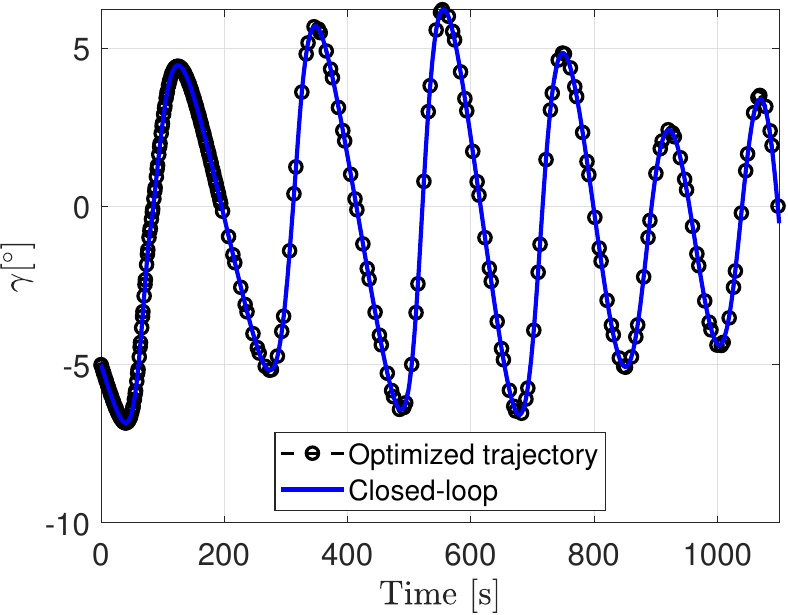}
\caption{Flight path angle}
\label{fig:CL_Nominal_FPA}
\end{subfigure}
\begin{subfigure}[t]{0.4\linewidth}
\includegraphics[width=1\textwidth]{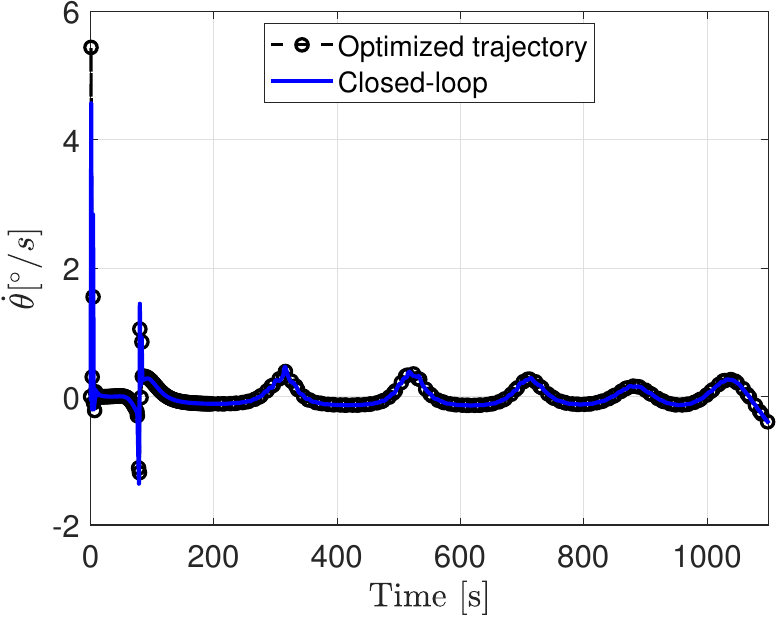}
\caption{Pitch rate}
\label{fig:CL_Nominal_pitch_rate}
\end{subfigure}
\caption{Optimized trajectory and nominal closed-loop profiles.}
\label{fig:CL_Nominal_state_control_trajectories}
\end{figure}

\subsubsection{Nominal Tracking and Comparison with the State-of-the-Art}
\label{sec:NominalClosed-loopTracking}
We first investigate the tracking performance without initialization errors or uncertainty. For this case, the if-else statements in 
Algorithm~\ref{alg:LTV-MPC-2} used to specify $s_V$ are not activated, and we set $s_V=10^{-6}$ to prioritize trajectory tracking. The 
closed-loop inertial coordinates are shown in Figs.~\ref{fig:Altitude_OptTrajectory_OL_nominalCL} 
and~\ref{fig:Downrange_OptTrajectory_OL_nominalCL}, and the corresponding tracking errors are shown in 
Fig.~\ref{fig:Closed_loop_Nominal_altitude_downrange_error}. The tracking performance in these coordinates is adequate, with maximum 
downrange and altitude deviations of approximately 400 m and 320 m, respectively. The tracking performance in the dynamic states is 
shown in Fig.~\ref{fig:CL_Nominal_state_control_trajectories}.

\begin{figure}[h!]
\centering
\begin{subfigure}[t]{0.495\linewidth}
\includegraphics[width=1\textwidth]{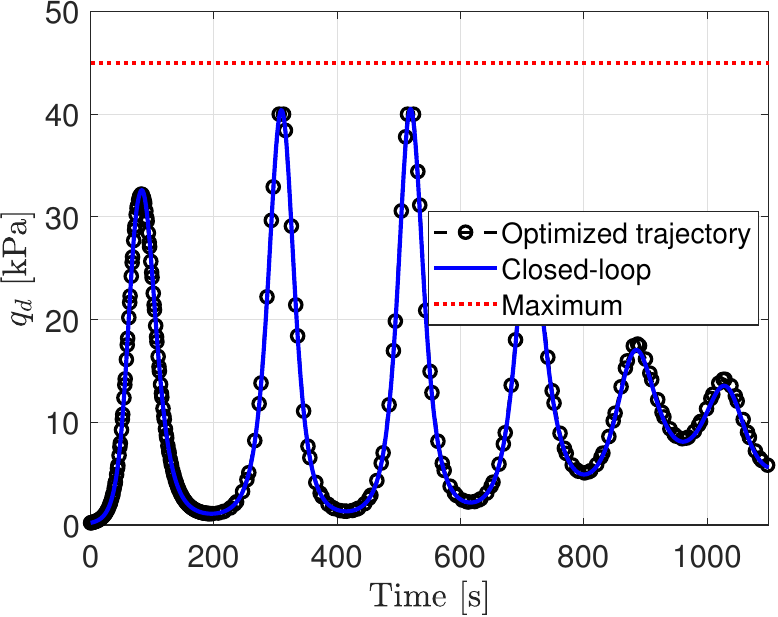}
\caption{Dynamic pressure}
\label{fig:CL_Nominal_dynamic_pressure_unconstrained}
\end{subfigure}
\begin{subfigure}[t]{0.495\linewidth}
\includegraphics[width=1\textwidth]{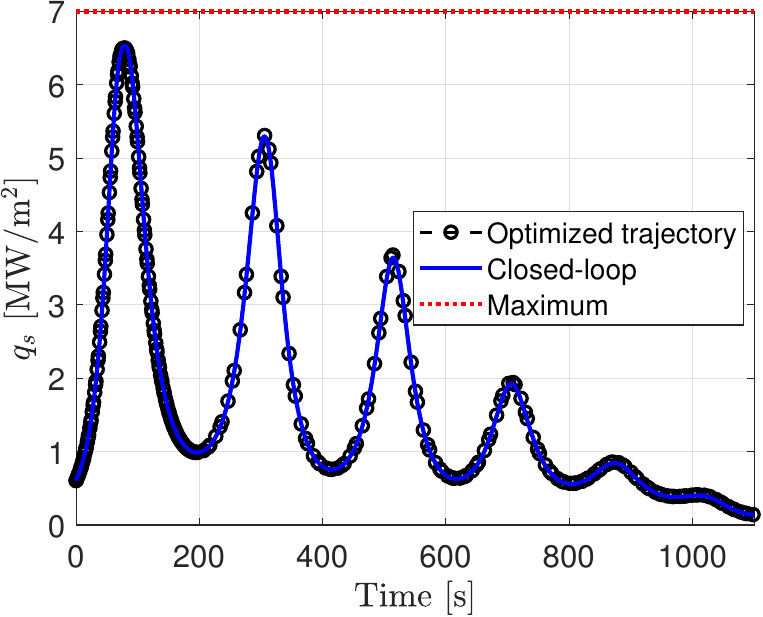}
\caption{Stagnation heat rate}
\label{fig:CL_Nominal_heat_rate_unconstrained}
\end{subfigure}
\caption{Dynamic pressure and stagnation heat rate along the optimized and nominal closed-loop trajectories; both stay within limits without explicit enforcement.}
\label{fig:CL_Nominal_QoI}
\end{figure}

The deflection angle is tracked adequately despite the discrepancy between the actuator models. The corresponding dynamic pressure and
stagnation heat rate are shown in Fig.~\ref{fig:CL_Nominal_QoI}. Although the associated speed constraints are not enforced in these 
simulations, both quantities remain within their specified thresholds due to the adequate tracking of the optimized trajectory by the 
LTV-MPC controller.

\begin{table}[!b]
\caption{Comparison of mean absolute tracking errors}
\label{table:nominal_tracking_error_comaprison}
\centering
\begin{tabular}{lccccccc}
\hline\hline
Method & $|\Delta \chi|$ (m) & $|\Delta h|$ (m) & $|\Delta V|$ (m/s) & $|\Delta \alpha|$ ($^\circ$) & $|\Delta \gamma|$ ($^\circ$) & $|\Delta \dot{\theta}|$ ($^\circ/\text{s}$) & $|\Delta \delta|$ ($^\circ$) \\
\hline
LTV-MPC & 265.2 & 145.2 & 0.57 & 0.2 & 0.022 & 0.01 & 0.058 \\
LQR & 245.89 & 248.73 & 1.41 & 0.375 & 0.032 & 0.0492 & 0.0706 \\
\hline\hline
\end{tabular}
\end{table}

\begin{figure}[!h]
\centering
\begin{subfigure}[t]{0.45\linewidth}
\includegraphics[width=1\textwidth]{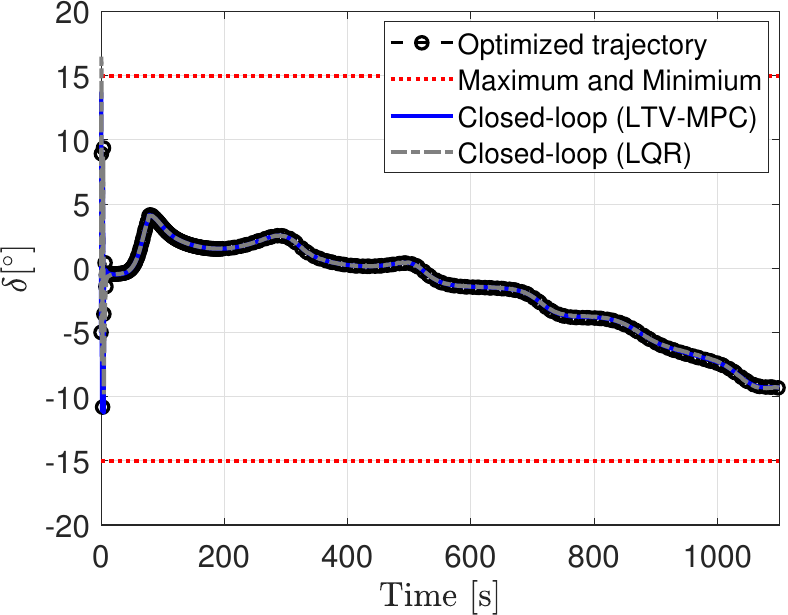}
\caption{Deflection angle}
\label{fig:CL_Nominal_deflection_angle}
\end{subfigure}
\begin{subfigure}[t]{0.45\linewidth}
\includegraphics[width=1\textwidth]{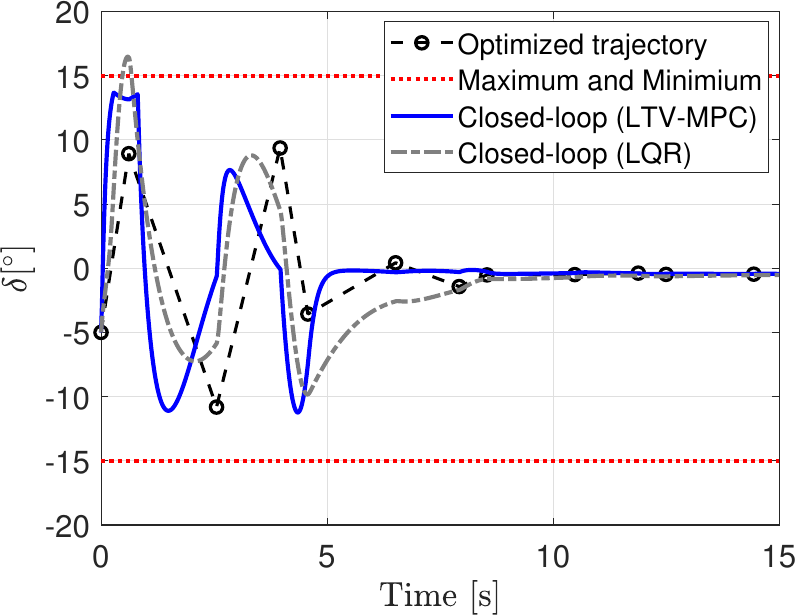}
\caption{Deflection angle (zoomed in)}
\label{fig:CL_Nominal_deflection_angle_zoomed}
\end{subfigure}
\begin{subfigure}[t]{0.45\linewidth}
\includegraphics[width=1\textwidth]{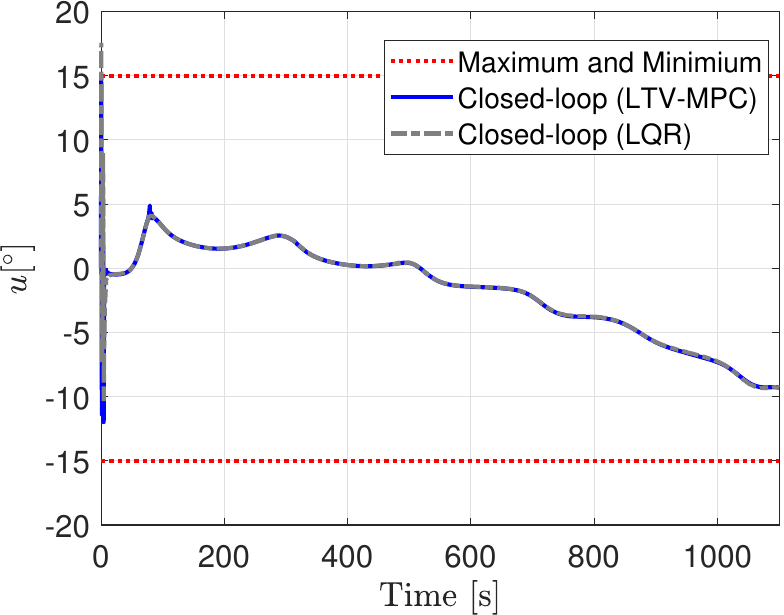}
\caption{Control input}
\label{fig:CL_Nominal_commanded_deflection_angle}
\end{subfigure}
\begin{subfigure}[t]{0.45\linewidth}
\includegraphics[width=1\textwidth]{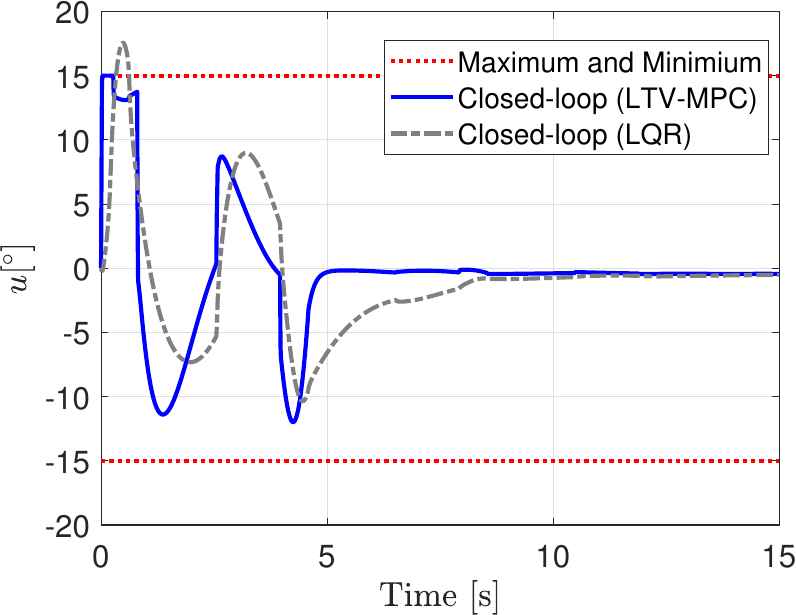}
\caption{Control input (zoomed in)}
\label{fig:CL_Nominal_commanded_deflection_angle_zoomed}
\end{subfigure}
\caption{Nominal closed-loop deflection angle and control input for LTV-MPC and LQR, with optimized-trajectory deflection data.}
\label{fig:CL_Nominal_MPC_LQR_comparison}
\end{figure}

For comparison with a state-of-the-art approach, we consider a linear quadratic regulator (LQR) as the closed-loop controller under 
the same simulation conditions. The mean absolute tracking errors obtained with the LTV-MPC and LQR controllers are reported in 
Table~\ref{table:nominal_tracking_error_comaprison}. 
The LTV-MPC controller yields lower mean absolute errors for the altitude, the dynamic states and the deflection angle, while the LQR controller yields a lower error in the downrange.
As illustrated in 
Fig.~\ref{fig:CL_Nominal_MPC_LQR_comparison}, the LQR controller also violates the deflection-angle and control-input constraints 
because these constraints are not explicitly enforced in the LQR design.

\subsubsection{Tracking Subject to Uncertainties}
Here, the objective is to investigate the performance of Algorithm~\ref{alg:LTV-MPC-2} in the presence of random perturbations in the 
aerodynamic coefficients, atmospheric density, and initial condition. The MPC parameters are unchanged from those used in 
Section~\ref{sec:NominalClosed-loopTracking}. The terminal speed constraint derived from the dynamic-pressure and stagnation-heat-rate
constraints, corresponding to the if-else statements in Algorithm~\ref{alg:LTV-MPC-2}, is enforced in these simulations. The 
corresponding parameters are
\begin{eqnarray*}
	\phi_d=0.8, && \qquad \phi_s=0.9,\qquad \phi_{V_1}=0.8,\qquad \phi_{V_2}=0.75,\qquad \phi_{V_3}=0.8,\qquad s_{V_1}=60 \\
	s_{V_2}=60, && \qquad s_{V_3}=80,\qquad p_{V_1}=1,\qquad p_{V_2}=p_{V_3}=3
\end{eqnarray*}

Initial-condition perturbations are specified as
\begin{equation*}
\vec{x}(0)=\vec{x}_r(0)+\Delta\vec{x}(0)
\end{equation*}
where $\vec{x}_r(0)$ corresponds to the first trajectory data point at $t=0$, and
\begin{equation*}
\Delta\vec{x}(0) = \tau \begin{bmatrix} 10~\text{m/s} & 3^\circ & -1^\circ & 2^\circ/\text{s} & 1^\circ 
\end{bmatrix}^\text{T}
\end{equation*}
Here, $\tau\in[-0.4,-0.2]\cup[0.2,0.4]$ is randomly sampled from a uniform distribution. Similarly, 10\% random perturbations drawn 
from uniform distributions are applied to the nominal atmospheric density and aerodynamic coefficient values.

\begin{figure}[hbt!]
\centering
\begin{subfigure}[t]{0.495\linewidth}
\includegraphics[width=1\textwidth]{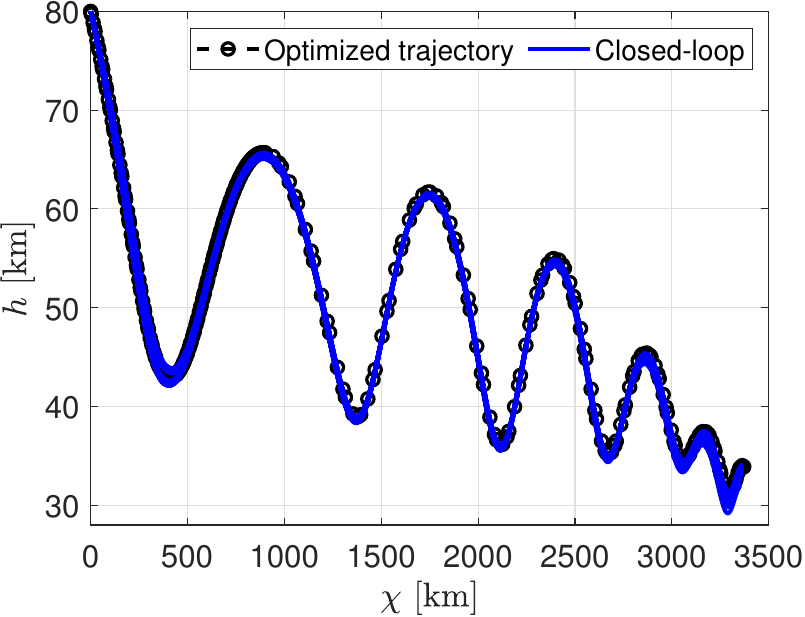}
\caption{Inertial coordinates}
\label{fig:CL_Uncertain_inertial_coordinates_constrained}
\end{subfigure}
\begin{subfigure}[t]{0.495\linewidth}
\includegraphics[width=1\textwidth]{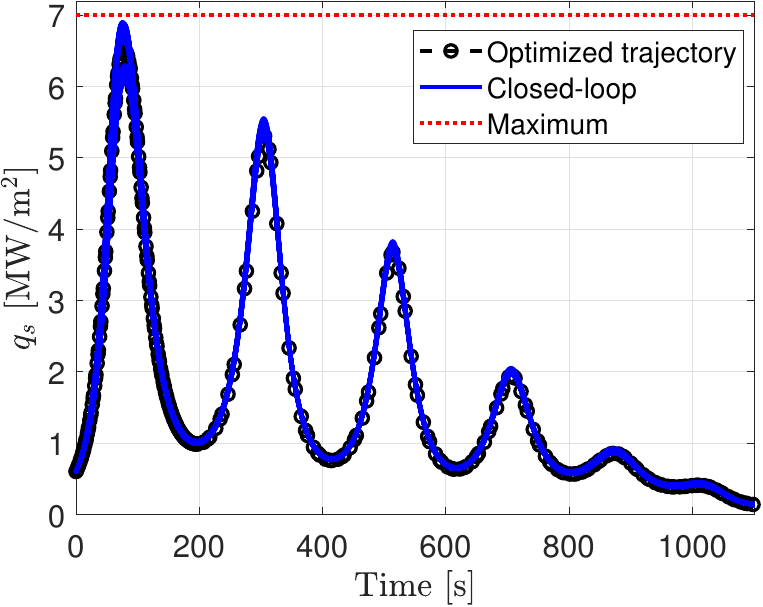}
\caption{Stagnation heat rate}
\label{fig:CL_Uncertain_heat_rate_constrained}
\end{subfigure}
\begin{subfigure}[t]{0.495\linewidth}
\includegraphics[width=1\textwidth]{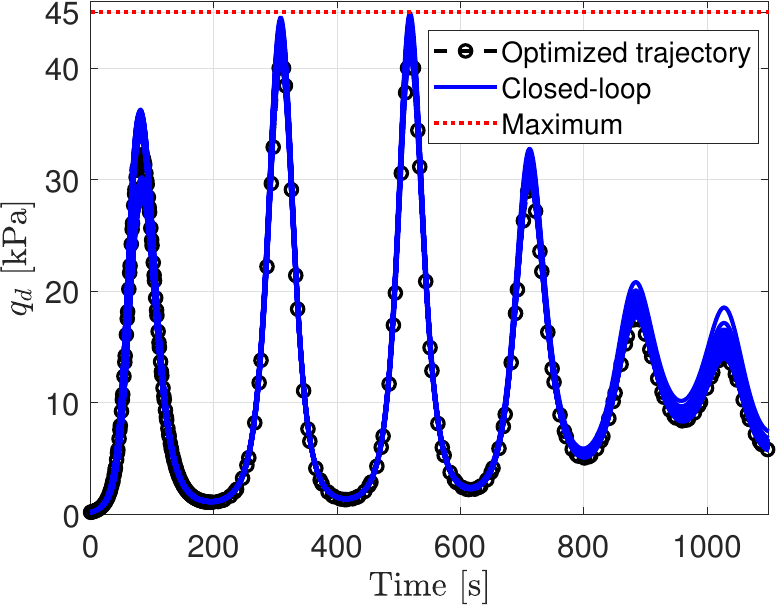}
\caption{Dynamic pressure}
\label{fig:CL_Uncertain_dynamic_pressure_constrained}
\end{subfigure}
\caption{The optimized trajectory and the associated closed-loop profiles subject to uncertainty.}
\label{fig:CL_MC_Runs}
\end{figure}

Results from 100 Monte Carlo simulations are shown in Fig.~\ref{fig:CL_Uncertain_inertial_coordinates_constrained} in terms of the 
inertial coordinates. As shown in Figs.~\ref{fig:CL_Uncertain_heat_rate_constrained} 
and~\ref{fig:CL_Uncertain_dynamic_pressure_constrained}, the dynamic-pressure and stagnation-heat-rate constraints are satisfied.

The closed-loop results demonstrate nominal robustness of the LTV-MPC controller. Although the controller is based on a linear model 
and does not explicitly account for uncertainties or disturbances, it provides constrained tracking of a trajectory that cannot be 
reproduced using the corresponding open-loop control inputs, as demonstrated in Section~\ref{sec:Open-loopresults}.

It is also important to note the limitations of the proposed LTV-MPC approach. We observed that the dynamic-pressure and heating 
constraints are not satisfied for several values of the initial-condition parameter $\tau\in[-0.2,0.2]$, even when the speed 
constraints are activated. Although appropriate tuning of the MPC parameters may alleviate this issue, a more thorough investigation 
is required and is left for future work.

Moreover, the degraded tracking performance in the presence of the speed constraints is largely attributable to the highly constrained
and underactuated nature of the tracking problem. The closed-loop trajectories are reshaped through drag modulation to satisfy the 
speed constraints. This causes the closed-loop flight-speed profile to deviate from the optimized trajectory and, consequently, leads 
to the observed degradation in tracking performance. An integrated guidance and control, or trajectory-control co-design, 
approach~\cite{bhattacharjee2025integrated,van2023feasibility} could simultaneously account for the constraints and mission-level 
performance objectives. Developing such an approach is a major component of our future work.

\section{Conclusions and Future Directions} 
\label{sec:Conclusions}
A multidisciplinary design analysis and optimization framework for the integrated trajectory optimization and closed-loop flight 
control of hypersonic gliding vehicles has been presented. By combining stationary-mesh least-squares Petrov--Galerkin 
projection-based model order reduction with multivariate polynomial approximations, the framework provides high-fidelity predictions 
of aerodynamic forces and moments at a computational cost compatible with rapid trajectory optimization and 
flight control. 

The open-loop control inputs obtained from trajectory optimization do not, in general, reproduce the nominal flight path because of 
discrepancies introduced by discrete collocation and interpolation. The proposed linear time-varying model predictive control scheme 
resolves these discrepancies through closed-loop trajectory tracking. By incorporating state-dependent speed limits to enforce 
dynamic pressure and stagnation heating constraints, the controller achieves robust trajectory tracking in the presence of initial 
state errors, atmospheric density variations, and aerodynamic perturbations.

Future work will focus on extending the framework to enable full trajectory and control co-design and on generalizing the integrated 
modeling and control architecture to more complex multi-phase re-entry missions.

\section*{Acknowledgments}
This material is based upon work supported by the Air Force Office of Scientific Research under award FA9550-22-1-0004.
The co-authors from Stanford University also acknowledge partial support from the Office of Naval Research under Grant
N00014-23-1-2877 and from the Air Force Office of Scientific Research under Grants FA9550-30-1-0358 and FA9550-24-1-0327. The authors gratefully acknowledge John Steinman, Rice University, for help in generating optimal trajectories and fits of aerodynamic coefficients.

\bibliography{Refs}
\end{document}